\documentclass[preprint,12pt]{elsarticle}
\usepackage{amsmath,amssymb,booktabs,graphicx}
\usepackage{xcolor}
\usepackage{longtable}
\usepackage{geometry}
\newlength{\PaperFigureWidth}
\newsavebox{\ReliabilityFigure}
\newsavebox{\ParetoFigure}
\newsavebox{\AltitudeMassGraphic}
\newsavebox{\ConstellationFigure}
\usepackage{placeins,tabularx}
\PassOptionsToPackage{hyphens}{url}
\usepackage[hidelinks]{hyperref}
\allowdisplaybreaks[2]
\journal{Acta Astronautica}
\begin{document}
\begin{frontmatter}
\title{Joint Constellation Design for a Dual-Layer Orbital Data Center Providing LLM Inference Services}

\nonumnote{%
  \rule{0pt}{1.05\baselineskip}%
  \textit{Parts of this work were presented at the 3rd IAA Conference on AI for Space}%
  \vspace{0.45\baselineskip}%
}

\author[a]{Hui-Cheol Yu}\author[a]{Minchan Song}\author[b]{Byeong-Un Jo\corref{cor1}}
\ead{bjo@sejong.ac.kr}\author[a]{Jaemyung Ahn} 

\cortext[cor1]{Corresponding author.}

\affiliation[a]{organization={Korea Advanced Institute of Science and Technology},
            addressline={291, Daehak-ro, Yuseong-gu},
            city={Daejeon},
            postcode={34141},
            state={},
            country={Republic of Korea}}
\affiliation[b]{organization={Sejong University},
            addressline={209, Neungdong-ro, Gwangjin-gu},
            city={Seoul},
            postcode={05006},
            state={},
            country={Republic of Korea}}

\begin{abstract}
An Orbital data center (ODC) has attracted increasing interest as an alternative to terrestrial computing infrastructure. A dawn–dusk sun-synchronous orbit favors solar power generation, but placing all computing satellites in a single orbital plane limits direct access from geographically dispersed ground sites. We address this limitation by jointly designing a Walker–Delta relay constellation and a single-plane computing constellation for large language model (LLM) inference. A multiobjective mixed-integer linear program formulation that couples the orbital geometry and size of both constellations with time-dependent routing and workload allocation is developed. The model assigns inference requests to available onboard processors and routes the responses back to the originating ground sites. For each candidate constellation, spacecraft mass and launch requirements have been assessed considering the impact of radiation exposure. A piecewise linear upper bound on the load-dependent delay term allows us to include processor queuing in the same formulation. The deployment cost index is minimized subject to site-specific service requirements and mean end-to-end latency constraints for various demand levels. A relaxation of the joint design problem provides a lower bound for assessing solution quality. In a one-year case study, the two-layer design served the full modeled demand while meeting the mean latency requirement. Under the baseline weights, the deployment cost index of the proposed dual-layer architecture was 37.65\% lower than that of a Walker–Delta constellation, at the cost of a 0.154 s increase in mean end-to-end latency.
\end{abstract}

\end{frontmatter}
\raggedbottom

\begin{center}
\small
\renewcommand{\arraystretch}{1.03}
% Use a distinct hyperlink destination for the unnumbered nomenclature.
\renewcommand*{\theHtable}{nomenclature.\arabic{table}}
\begin{longtable}{@{}l@{\quad}c@{\quad}>{\raggedright\arraybackslash}p{.74\linewidth}@{}}
\multicolumn{3}{c}{\textbf{Nomenclature}}\\[0.5em]
$\mathcal C$       & $=$ & Set of candidate relay constellations \\
$\mathcal D$       & $=$ & Set of candidate computing constellations \\
$\mathcal G$       & $=$ & Set of ground regions \\
$\mathcal T$       & $=$ & Set of evaluation intervals \\
$y_c$            & $=$ & Binary variable indicating selection of relay constellation $c$ \\
$y_d$            & $=$ & Binary variable indicating selection of computing constellation $d$ \\
$N_C$              & $=$ & Number of relay satellites deployed \\
$N_D$              & $=$ & Number of computing satellites deployed, including spares \\
$G_d$              & $=$ & Initial number of computing satellites in candidate $d$ \\
$K_d$              & $=$ & Minimum number of operational computing satellites in candidate $d$ \\
$\Lambda_{gt}$     & $=$ & Request rate in region $g$ during interval $t$ \\
$\Delta_t$         & $=$ & Duration of interval $t$ \\
$\tau$             & $=$ & Minimum fraction of annual demand to serve in each region \\
$u_{gt}$           & $=$ & Binary admission decision for region $g$ in interval $t$ \\
$b_{\ell t}$       & $=$ & Binary variable indicating whether physical link $\ell$ is active in interval $t$ \\
$V_{\ell t}$       & $=$ & Availability of physical link $\ell$ in interval $t$ \\
$C_{et}$           & $=$ & Data rate of directed link $e$ in interval $t$ \\
$\gamma$           & $=$ & Usable fraction of the link data rate \\
$B^q$              & $=$ & Size of a type-$q$ message \\
$d^q_{et}$         & $=$ & One-hop delay for a type-$q$ message on directed link $e$ in interval $t$ \\
$\lambda_{gwt}$    & $=$ & Request rate assigned to GPU $w$ from region $g$ in interval $t$ \\
$\lambda_{wt}$     & $=$ & Total request rate assigned to GPU $w$ in interval $t$ \\
$f^q_{egwt}$       & $=$ & Flow rate of type-$q$ messages on link $e$ for region $g$ and GPU $w$ in interval $t$ \\
$\rho_{\max}$      & $=$ & Upper bound on GPU utilization \\
$z_{wt}$           & $=$ & Linear approximation of the product of request rate and mean GPU sojourn time \\
$L_{\max}$         & $=$ & Upper bound on mean end-to-end latency for admitted requests \\
$N_{\rm req}$      & $=$ & Total number of admitted requests over the evaluation period \\
$A$                & $=$ & Total useful computation \\
$J_{\rm cost}$      & $=$ & Deployment cost index  \\

\addlinespace[0.7em]
\multicolumn{3}{@{}l}{\textbf{Subscripts}}\\*
$c$ & $=$ & Candidate relay constellation \\
$d$ & $=$ & Candidate computing constellation \\
$g$ & $=$ & Ground region \\
$t$ & $=$ & Evaluation interval \\
$j$ & $=$ & Satellite \\
$n$ & $=$ & Network node \\
$\ell$ & $=$ & Physical link \\
$e$ & $=$ & Directed link \\
$w$ & $=$ & GPU \\
$k$ & $=$ & Secant segment \\

\addlinespace[0.7em]
\multicolumn{3}{@{}l}{\textbf{Superscripts}}\\*
$C$, $D$ & $=$ & Relay and computing layers, respectively \\
$q$ & $=$ & Message type (input $\mathrm{in}$ or response $\mathrm{out}$) \\
$+$, $-$ & $=$ & Outgoing and incoming directions at a node, respectively \\

\end{longtable}
% The nomenclature is outside the numbered table sequence.
\addtocounter{table}{-1}
\end{center}

\section{Introduction}\label{sec1}

The rapid growth in the use of artificial intelligence (AI) and large-scale computing services has led to a surge in demand for data center infrastructure. According to the International Energy Agency (IEA), data centers worldwide consumed approximately 415~TWh of electricity in 2024. Under its base case, the IEA projects that consumption will reach approximately 945~TWh by 2030~\cite{IEA2025EnergyAI}. Developing terrestrial data centers, however, poses challenges in connecting to the power grid, securing suitable sites, and obtaining the resources needed for cooling. Terrestrial data centers also cause problems such as noise and excessive use of local resources. Orbital data centers (ODCs) have attracted considerable interest as an alternative approach to building computing infrastructure. By deploying and operating data centers in orbit, we can make efficient use of the high solar energy in space and overcome the limitations of terrestrial data centers. Launch costs, satellite deployment, radiation exposure, waste heat rejection, and communications nevertheless remain significant challenges~\cite{Periola2019SBDC,Aili2025CarbonNeutral,Turyshev2026ODC,GAO2026SpaceDC}.

ODCs have many applications, and different applications may call for constellations that serve different purposes. In recent years, companies and government-funded research projects have proposed a range of architectures, including large-scale ODCs that meet the demand for AI computing from ground users and distributed computing platforms that process space-generated data in orbit. Table~\ref{tab:odc-initiatives} compares representative ODC projects in terms of their computing objectives, orbits, deployment scale, and communication methods.

\begin{table}[!htbp]
\centering
\footnotesize
\setlength{\tabcolsep}{4pt}
\renewcommand{\arraystretch}{1.14}
\caption{Representative commercial and government-funded ODC projects as of December 2026.}
\label{tab:odc-initiatives}
\begin{tabularx}{\columnwidth}{@{}
>{\raggedright\arraybackslash}p{.175\columnwidth}
>{\raggedright\arraybackslash}p{.18\columnwidth}
>{\raggedright\arraybackslash}p{.245\columnwidth}
>{\raggedright\arraybackslash}X@{}}
\toprule
\textbf{Developer / project} &
\textbf{Orbits of computing satellites} &
\textbf{Deployment scale and development stage} &
\textbf{Computing objectives and communication architecture} \\
\midrule
SpaceX\newline Starmind &
Orbits inclined at about $30^\circ$ and sun-synchronous orbits (SSOs), both at 500--1,002~km &
Up to 1,000,000 satellites. The FCC granted partial approval subject to conditions in November 2026. &
AI computing for ground users. Optical intersatellite links (OISLs) connect computing satellites to one another and to the existing Starlink constellation~\cite{FCC2026SpaceXODC,FCC2026StarmindOrder}. \\
\addlinespace
Google\newline Project Suncatcher &
Dawn--dusk SSO (DDSSO) at a mean altitude of 650~km in an example design &
81 satellites within a 1~km radius in the example design. Google launched one demonstration satellite in October 2026. &
Large-scale machine learning using tensor processing units (TPUs). High-speed OISLs connect computing satellites flying in close formation~\cite{Aguera2026Suncatcher,Google2026SuncatcherPrototype}. \\
\addlinespace
Starcloud &
SSOs at 600--850~km. The white paper considers a DDSSO. &
Up to 88,000 satellites in the 2026 FCC application. Starcloud launched one demonstration satellite, Starcloud-1, in 2025. &
Large-scale AI training and inference. Starcloud demonstrated in-orbit computing with an NVIDIA H100 GPU and proposed OISL connections to other commercial low Earth orbit (LEO) constellations~\cite{Starcloud2024Whitepaper,FCC2026StarcloudODC,Starcloud1Mission}. \\
\addlinespace
EU\newline ASCEND\newline (Horizon Europe) &
1,400~km &
The initial system design in the feasibility study comprises 13 building blocks rated at about 800~kW each. &
Providing the computing capabilities of terrestrial data centers in orbit. The design calls for in-orbit assembly of the modules and high-speed optical communications between them~\cite{EC2024ASCEND,ASCEND2024Activities}. \\
\addlinespace
China\newline Zhejiang Lab\newline Three-Body Computing Constellation\par\smallskip ADAspace\newline Star Compute &
DDSSOs, SSOs, and low-inclination orbits at 500--1,000~km in the Star Compute plan &
Star Compute calls for 2,400 inference satellites and 400 training satellites. The first 12 Three-Body satellites were launched in 2025. &
In-orbit data processing, AI training, and inference. Intersatellite links enable distributed computing and reduce the volume of data transmitted to the ground~\cite{ChinaGov2025ThreeBody,SCIO2026StarCompute}. \\
\bottomrule
\end{tabularx}
\end{table}

SpaceX and Starcloud propose connecting their computing constellations to existing communication constellations or those of other commercial operators. Google's Project Suncatcher proposes a constellation of computing satellites flying in close formation to provide high bandwidth between satellites. China's Star Compute plan also specifies how many satellites will perform AI training and how many will perform inference. As these examples illustrate, the requirements for ground coverage, intersatellite bandwidth, and latency may differ between ODCs that provide AI computing services to ground users and those that primarily distribute computation among satellites or process data generated in space. For inference services to ground users in particular, key design considerations include providing sufficient computing capacity, ensuring ground access, and establishing communication paths to the computing satellites.

A common feature of these proposals is that they place ODCs in a particular type of sun-synchronous orbit (SSO), the dawn--dusk sun-synchronous orbit (DDSSO), to ensure long periods of sunlight for the computing satellites. Satellites in a DDSSO follow the boundary between day and night on Earth and experience long periods of sunlight, which benefit power-intensive computing payloads. Restrictions on the longitude of the ascending node, however, limit ground access. Addressing this limitation requires deploying communication satellites in low Earth orbit (LEO) at various inclinations. Two constellations serving distinct purposes are therefore essential for an ODC to process requests from the ground.

A heterogeneous architecture comprising a relay constellation and a DDSSO computing constellation allows us to separate these two functions. However, the links available between the two layers vary over time, and transmitting data to their destination requires more relay hops. Determining how many satellites to deploy and how much network capacity to provide in each layer also becomes more complex. The two layers must therefore be designed jointly. The altitude, inclination, relative phasing, and number of satellites in the relay constellation affect link visibility, path latency, and the volume of traffic reaching the computing layer. Conversely, the orbits of the computing satellites and the processing capacity of their onboard servers determine the relay infrastructure required. Given the sensitivity of computing satellites to radiation, the design must also account for radiation effects, shielding, and thermal management.

Early studies of space-based computing examined the concept of integrating data centers into satellite networks~\cite{Periola2019SBDC,Peng2023SatelliteDataCenters}. Gumiela et al.~\cite{Gumiela2023Benchmarking} analyzed ODC architectures for the distributed processing of Earth observation data. Bleier et al.~\cite{Bleier2023MicroDC,Bleier2025Architecting} studied small-scale ODCs and considered cost in the design of hardware configurations. Aili et al.~\cite{Aili2025CarbonNeutral} discussed the future development and sustainability of ODCs. These studies proposed system concepts for ODCs and identified specific physical constraints that influence their design.

More recently, research has progressed from assessing the feasibility of onboard computing to optimizing the deployment of computing constellations. Sun et al.~\cite{Sun2025ComputingLEO} optimized coverage, transmission performance, and computing performance in an ultradense LEO computing constellation. Ge et al.~\cite{Ge2026OptimalSBDC} formulated ODC design as a multiobjective optimization problem and used an NSGA-II-based method to analyze the relationships among cost, access delay, and task success rate in a Walker constellation equipped with computing hardware. In a study of architectures that combine different orbits, Im and Choi~\cite{Im2026MultiShell} proposed pairing a layer of satellites in sun-synchronous orbits with a large LEO constellation. Im et al.~\cite{Im2026Performance} evaluated the effects of DDSSO altitude, computing performance, and task size on latency and task success rate. Wang et al.~\cite{Wang2026SpaceEdgeCloud} subsequently proposed a space edge--cloud architecture in which a LEO satellite network handles most communications and a DDSSO satellite cluster performs most of the computation. Other studies have examined communication-efficient ODC architectures and methods for controlling satellite networks with multiple orbital layers~\cite{Sun2026CommunicationEfficient,Sun2026EdgeTopology}. Thus, several studies have discussed architectures that assign ground access and high-performance computing to separate layers. However, the problem of \emph{jointly determining the design variables of the relay and computing constellations} under a common set of constraints on service requirements, available power, network capacity, and cost has received limited attention. A benchmark is also needed to assess the quality of heuristic solutions within an explicitly defined discrete model and to compare them with solutions whose optimality has been verified.

Several methods from the constellation design literature can help address this problem. The Walker pattern represents the geometry of a symmetric constellation with a small number of parameters~\cite{Walker1984Constellations}. Researchers have used multicriteria optimization to evaluate coverage and other aspects of constellation design~\cite{Huang2021Multicriteria,Lee2020Regional}. Studies of multilayer constellations have examined deployment strategies under uncertain demand~\cite{Anderson2022FlexibleML}. More recent methods explicitly account for network operations and time-varying interactions between layers~\cite{Lu2026MultiLayer}. Researchers have applied mixed-integer linear programming (MILP) to identify optimal constellation deployments that meet specified coverage requirements~\cite{WilliamsRogers2026MILP} and to coordinate tasks among heterogeneous satellites~\cite{Kim2026HeteroMILP}. Other work has applied MILP to the design of ground infrastructure and intersatellite links~\cite{Pachler2025GroundMILP}. However, incorporating orbital visibility, the effects of eclipses on computing availability, time-varying intersatellite routes, server congestion, and the trade-off between cost and performance into a single ODC design problem introduces both discrete and continuous variables and generally leads to a nonlinear formulation. Addressing this problem therefore requires complementary optimization methods suited to the level of detail in the physical model.

In this study, we jointly design two different types of constellations for an ODC that meets ground users' demand for large language model (LLM) inference. A Walker--Delta relay constellation provides ground access and relays requests, and a computing constellation in a single DDSSO plane performs inference. Ground terminals transmit requests to relay satellites over radio links. The requests then travel over optical intersatellite links to the computing satellites, where graphics processing units (GPUs) process them. The resulting responses return through the relay satellites to the regions where the requests originated. The number of requests the system can process therefore depends on the computing capacity of the onboard GPUs, the access windows in each region, the availability of intersatellite paths, link data rates, and the time requests spend waiting for a GPU. To account for these factors, we formulate a single multiobjective MILP that selects candidate orbits, determines which links to activate over time, assigns requests to GPUs, and routes inputs and responses. The model maximizes the overall fraction of requests served and minimizes a cost index that represents the resources required for deployment. It sets a lower bound on the fraction of requests served in each region and an upper bound on mean end-to-end latency. Numerical experiments evaluated time-varying ground access and the performance of the computing satellites under a fixed LLM inference workload. To assess the effect of separating the two functions, we compared the proposed architecture with a single Walker--Delta constellation in which every satellite handles both communications and inference. The workload and service requirements were identical for both architectures. This study makes four contributions.
\begin{enumerate}
\item A dual-layer ODC architecture is proposed for LLM inference. A Walker--Delta constellation relays requests and responses between ground users and computing satellites in a single DDSSO plane. An end-to-end service model links the transmission of each request from the ground to onboard inference and the return of the response to the originating region.
\item The two constellations are modeled jointly to capture how their orbital geometry and size affect ground access, intersatellite connectivity, network capacity, and computing availability. Estimates of satellite mass and deployment resources account for the effects of sunlight and radiation exposure on the sizing of the power system, thermal control system, and radiation shielding in each orbit.
\item The joint constellation design problem is formulated as a single multiobjective MILP. The MILP combines discrete design variables and continuous operational variables to optimize orbital geometry, satellite counts, time-varying communication routes, and GPU workload assignments. For each service target, we use a lower bound from a relaxation of the MILP to quantify the optimality gap.
\item The trade-off between the fraction of requests admitted and the resources required for deployment is quantified over one year of simulated LLM inference demand. To assess the effect of separating communications and computing, we compare the proposed architecture with a single Walker--Delta constellation that combines both functions. Sensitivity analyses examine how the dual-layer constellation scales with demand and how well it maintains service when computing satellites fail.
\end{enumerate}

\section{System Architecture and Service Requirements}\label{sec2}
\subsection{ODC constellation architecture}\label{sec2-architecture}

\begin{figure}[!htbp]
\centering
\includegraphics[width=\linewidth]{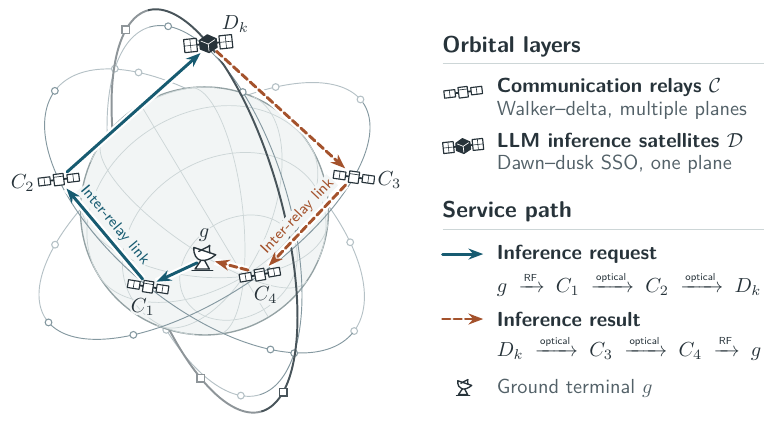}
\caption{Paths of an LLM inference request and its response in the dual-layer ODC.}
\label{fig:system-architecture}
\end{figure}

Figure~\ref{fig:system-architecture} shows how the dual-layer ODC provides LLM inference to users on the ground. The relay layer \(C\) uses a Walker--Delta constellation to provide ground access and forward requests. The computing satellites in layer $D$ perform inference in a single DDSSO plane. A user terminal sends a request over a radio-frequency link to a relay satellite. The request then travels over optical intersatellite links to a computing satellite, which generates the response and sends it back through the relay layer to the originating region. The model allows the input and the response to follow different routes between the two layers.

Separating these functions allows us to extend ground coverage while keeping the computing satellites in an orbit with long periods of sunlight. In the relay layer, the orbital elements, number of orbital planes, and number of satellites per plane determine when users in each region can access the constellation. For the computing layer, we specify the altitude of the DDSSO, the number of satellites, and their initial phase. The relative positions of the satellites in the two layers determine which links are available, and the number of operational computing satellites determines how many requests the system can process concurrently.

Constellation designers often choose from a discrete set of orbital slots or enumerate candidate Walker configurations~\cite{Lee2020Regional,WilliamsRogers2026MILP,JeonPark2025Constellation}. We characterize each candidate relay constellation $c$ by its altitude $h_c$, inclination $i_c$, number of orbital planes $P_c$, number of satellites per plane $S_c$, and Walker phasing parameter $F_c$~\cite{Walker1984Constellations}. A relay satellite can establish a radio link with a region only if its elevation angle as seen from that region meets the minimum requirement. The number of ground beams limits how many regions the satellite can serve simultaneously. Each candidate computing constellation $d$ comprises $G_d$ computing satellites equally spaced along a single DDSSO at altitude $h_d$.

The selected pair $c$ and $d$ must provide ground access, communication paths, and sufficient computing capacity. We compare configurations that meet the regional service requirements and the latency limit in terms of total useful computation and the deployment cost index.

\subsection{Inference service and design objectives}\label{sec2-service}

A single ground site represents each region $g\in\mathcal G$. The evaluation period consists of intervals $t\in\mathcal T$ of duration $\Delta_t$. For each interval, we calculate satellite positions and link visibility at a representative instant and use those values to assign ground access and select routes throughout the interval.

At a request rate of $\Lambda_{gt}$, region $g$ generates $\Delta_t\Lambda_{gt}$ requests during interval $t$. The binary variable $u_{gt}$ equals 1 if the system admits all of these requests and 0 if it admits none. The system can distribute admitted requests among multiple GPUs. Rejected requests do not carry over to the next interval. The number of admitted requests $N_{\rm req}$ follows from Eq.~\eqref{eq:sec2-admitted-requests} and the total number of requests $N_{\rm dem}$ from Eq.~\eqref{eq:sec2-offered-requests}. Equations~\eqref{eq:sec2-coverage} and~\eqref{eq:sec2-regional-coverage} give the overall fraction of demand served $C_{\rm req}$ and the corresponding fraction $C_{{\rm req},g}$ for each region.
\begin{equation}
N_{\rm req}=\sum_{g,t}\Delta_t\Lambda_{gt}u_{gt},
\label{eq:sec2-admitted-requests}
\end{equation}
\begin{equation}
N_{\rm dem}=\sum_{g,t}\Delta_t\Lambda_{gt},
\label{eq:sec2-offered-requests}
\end{equation}
\begin{equation}
C_{\rm req}=N_{\rm req}/N_{\rm dem},
\label{eq:sec2-coverage}
\end{equation}
\begin{equation}
C_{{\rm req},g}=
\frac{\sum_t\Delta_t\Lambda_{gt}u_{gt}}
     {\sum_t\Delta_t\Lambda_{gt}}.
\label{eq:sec2-regional-coverage}
\end{equation}

We require $C_{{\rm req},g}\ge\tau$ in every region $g$. This threshold applies to the fraction of demand served over the entire evaluation period. The joint objectives are to maximize total useful computation $A=F_{\rm req}N_{\rm req}$ and minimize the deployment cost index. For a fixed amount of computation per request $F_{\rm req}$ and a fixed total number of requests $N_{\rm dem}$, maximizing $A$ is equivalent to maximizing the overall fraction of demand served $C_{\rm req}$. In the results, we also use $f$ and $f_g$ to denote the overall and regional fractions of demand served, respectively.

\subsection{Latency and deployment cost index models}\label{sec2-latency}

The end-to-end latency of an inference request comprises the time to transmit the input, the waiting time at the GPU, the GPU service time, and the time to transmit the response. For two relay satellites $u$ and $v$, we denote the physical link by $\ell=\{u,v\}$ and the directed link from $u$ to $v$ by $e=(u,v)$. The message type $q$ distinguishes the input ($q=\mathrm{in}$) from the response containing the inference result ($q=\mathrm{out}$).

For a message of type $q$ traversing directed link $e$ in interval $t$, the delay per hop is
\begin{equation}
 d^q_{et}=
 \frac{\|\boldsymbol r_{ut}-\boldsymbol r_{vt}\|}{c_{\rm light}}
 +\frac{B^q}{C_{et}}+\delta_v .
\end{equation}

The first term gives the signal propagation time between nodes at positions $\boldsymbol r_{ut}$ and $\boldsymbol r_{vt}$, where $c_{\rm light}$ is the speed of light. The second term gives the serialization time required to place all $B^q$ bits of the message on the link at data rate $C_{et}$. The final term $\delta_v$ is the processing time at node $v$ after the entire message arrives. Each intermediate node receives the complete message before forwarding it. The transmission delay for each message is therefore the sum of the hop delays along its route. The input and response may follow different routes.

We model each GPU as a single inference server that processes requests one at a time in order of arrival, without batching. A request that arrives while the GPU is busy waits in the queue. Within each evaluation interval, we assume that requests assigned to a GPU arrive according to a Poisson process with rate $\lambda$. The model assumes that GPU service times are independent and identically distributed. They are also independent of the arrival process.

Input and output lengths can vary across requests, leading to differences in GPU service time. The $M/G/1$ queue in our model allows for a general service time distribution. At a fixed arrival rate and mean service time, greater variability in service time increases the mean waiting time. In the annual baseline experiment, we hold the service time constant, which gives the $M/D/1$ case with $m_2=D^2$. At arrival rate $\lambda$, the Pollaczek--Khinchine formula~\cite{Kleinrock1975Queueing} gives the mean GPU sojourn time as
\begin{equation}
  R(\lambda)=D+\frac{\lambda m_2}{2(1-\lambda D)},\qquad \lambda D<1 .
  \label{eq:v51-mg1}
\end{equation}

In Eq.~\eqref{eq:v51-mg1}, $D$ and $m_2$ denote the mean and second moment of the GPU service time, respectively. The first term gives the mean service time and the second gives the mean waiting time. To calculate the mean end-to-end latency $L_{\rm avg}$, we first multiply the mean sojourn time at each GPU by the number of requests it processes. Summing these products over all GPUs and adding the total communication delay for inputs and responses gives the cumulative latency. The mean equals this total divided by the number of admitted requests and must not exceed $L_{\max}$.

Mass, power demand, heat rejection, and launch costs all affect the economic viability of an ODC~\cite{Turyshev2026ODC}. To compare the resources that different designs require, we define a dimensionless deployment cost index  $J_{\rm cost}$. It accounts for the number of relay satellites $N_C$, the number of onboard GPUs $N_{\rm GPU}$, the number of onboard communication terminals $N_T$, the total allocated mass $M_{\rm tot}$, the total design power $P_{\rm tot}$, the total heat rejection requirement $Q_{\rm tot}$, and the number of launches $n_{\rm launch}$. We normalize each quantity by a positive reference value and take the weighted sum of the resulting ratios~\cite{gwon2026two,jo2022optimal}.
\begin{equation}
\begin{aligned}
J_{\rm cost}={}&
  \omega_C\frac{N_C}{\overline N_C}
+ \omega_{\rm GPU}\frac{N_{\rm GPU}}{\overline N_{\rm GPU}}
+ \omega_T\frac{N_T}{\overline N_T} \\
&{}+ \omega_M\frac{M_{\rm tot}}{\overline M}
+ \omega_P\frac{P_{\rm tot}}{\overline P}
+ \omega_Q\frac{Q_{\rm tot}}{\overline Q}
+ \omega_L\frac{n_{\rm launch}}{\overline n_{\rm launch}} .
\end{aligned}
\label{eq:sec2-resource}
\end{equation}

For the selected constellations $c$ and $d$, let $N_C$ and $N_D$ denote the numbers of relay and computing satellites, respectively. Each computing satellite carries $n_{{\rm GPU},D}$ GPUs. Each relay satellite carries $k_C$ communication terminals, and each computing satellite carries $k_D$. Equations~\eqref{eq:total-gpus}--\eqref{eq:total-heat} give the system totals.
\begin{equation}
N_{\rm GPU}=n_{{\rm GPU},D}N_D,
\label{eq:total-gpus}
\end{equation}
\begin{equation}
N_T=k_C N_C+k_D N_D,
\label{eq:total-terminals}
\end{equation}
\begin{equation}
M_{\rm tot}=\widetilde m_C N_C+\widetilde m_D N_D,
\label{eq:total-mass}
\end{equation}
\begin{equation}
P_{\rm tot}=P_C N_C+P_D N_D,
\label{eq:total-power}
\end{equation}
\begin{equation}
Q_{\rm tot}=Q_C N_C+Q_D N_D.
\label{eq:total-heat}
\end{equation}

Here $\widetilde m_X$, $P_X$, and $Q_X$ denote the allocated mass, design power, and heat rejection requirement per satellite in layer $X$, respectively.

\subsection{Estimating per-satellite mass and deployment cost}\label{sec2-mass-cost}

\paragraph{Onboard equipment and design power}
Each satellite in layer $X\in\{C,D\}$ carries $n_{{\rm RF},X}$ radio-frequency (RF) terminals for ground links and $n_{{\rm opt},X}$ optical terminals, for a total of $k_X=n_{{\rm RF},X}+n_{{\rm opt},X}$ terminals. To estimate the mass and power draw of the processing hardware on a computing satellite, we scale the mass $m_{\rm srv}$ and power draw $P_{\rm srv}$ of a reference server in proportion to the number of onboard GPUs. For a reference server with $n_{{\rm GPU},{\rm srv}}$ GPUs, the scale factor is $n_{{\rm GPU},D}/n_{{\rm GPU},{\rm srv}}$. For relay satellites, we treat the mass and power draw of the processing hardware as separate inputs. Let $m_{{\rm host},X}$ and $P_{{\rm host},X}$ denote the processing hardware mass and baseline power draw, respectively, for each layer. The design power per satellite is

\begin{equation}
P_X = \frac{(1+f_{\rm aux})P_{{\rm host},X}
            +n_{{\rm opt},X}P_{\rm opt}+n_{{\rm RF},X}P_{\rm RF}+P_0}{\eta}.
\label{eq:mass-bus-power}
\end{equation}

The fraction $f_{\rm aux}$ expresses the auxiliary load relative to the baseline power draw of the processing hardware. The term $P_0$ accounts for loads common to all satellites, and $\eta$ denotes the power conversion efficiency. The design power is $P_{\rm opt}$ per optical terminal and $P_{\rm RF}$ per RF terminal.

\paragraph{Solar arrays, batteries, and radiators}

Let $R_E$ and $\mu_E$ denote Earth's radius and gravitational parameter, respectively. A circular orbit at altitude $h$ has period $T_{\rm orb}=2\pi\sqrt{(R_E+h)^3/\mu_E}$. For the relay layer, the maximum eclipse duration $t_{{\rm e},C}$ corresponds to the case in which the direction to the Sun lies in the orbital plane. For each candidate computing constellation, we project the unit vector toward the Sun onto the DDSSO plane and find the maximum projection length $u_{\max}(h)$ over the entire evaluation period. If $u_{\max}(h)=0$, the computing satellites remain in sunlight and $t_{{\rm e},D}=0$. In what follows, $t_{\rm e}$ and $t_{\rm sun}$ denote the eclipse and sunlight durations for the layer under consideration. A cylindrical model of Earth's shadow~\cite{Rickman2023OnOrbitThermal} gives the following maximum eclipse durations and corresponding sunlight durations.

\begin{equation}
\begin{aligned}
t_{{\rm e},C} &= \frac{T_{\rm orb}}{\pi}\arcsin\!\left(\frac{R_E}{R_E+h}\right)
\end{aligned}
\end{equation}

\begin{equation}
\begin{aligned}
t_{{\rm e},D} &= \frac{T_{\rm orb}}{\pi}\arccos\!\left(
\min\!\left\{1,\frac{\sqrt{1-[R_E/(R_E+h)]^2}}{u_{\max}(h)}\right\}\right)
\end{aligned}
\end{equation}

\begin{equation}
\begin{aligned}
t_{{\rm sun},X} &= T_{\rm orb}-t_{{\rm e},X}
\end{aligned}
\label{eq:mass-eclipse}
\end{equation}

The required end-of-life solar array power $P_{\rm SA}$ covers both satellite operation in sunlight and battery recharging to replace the energy consumed during eclipse~\cite{JAXA2009PowerSubsystem}. Each panel produces $P_{{\rm wing},X}$ at the beginning of life and retains a fraction $f_{\rm SA}$ of that output at the end of life. The following equations give the required array power and panel count $n_{\rm SA}$.

\begin{equation}
P_{\rm SA}=\frac{P_X}{\eta}+\frac{P_Xt_{\rm e}}{\eta^3t_{\rm sun}},
\end{equation}
\begin{equation}
n_{\rm SA}=\left\lceil\frac{P_{\rm SA}}{f_{\rm SA}P_{{\rm wing},X}}\right\rceil.
\label{eq:mass-array-sizing}
\end{equation}

Both the energy demand over the eclipse and the instantaneous power demand constrain the number of battery packs $n_{\rm bat}$. The battery retains a fraction $f_{\rm bat}$ of its rated capacity at the end of life, and $\mathrm{DoD}$ denotes the allowable depth of discharge. Each pack has a rated energy capacity $E_{\rm pack}$, a minimum voltage $V_{\min}$,
and a maximum current $I_{\max}$. With $P_X$ in watts and $t_{\rm e}$ in hours, the required rated energy capacity $E_{\rm bat}$ is in watt-hours.

\begin{equation}
\begin{aligned}
E_{\rm bat}&=\frac{P_Xt_{\rm e}}{\eta f_{\rm bat}\,\mathrm{DoD}}
\end{aligned}
\end{equation}
\begin{equation}
\begin{aligned}
n_{\rm bat}=\max\left\{
  \left\lceil\frac{E_{\rm bat}}{E_{\rm pack}}\right\rceil,
  \left\lceil\frac{P_X}{\eta V_{\min}I_{\max}}\right\rceil
\right\}
\end{aligned}
\label{eq:mass-battery-sizing}
\end{equation}

We compare the thermal load during simultaneous satellite operation and battery charging in sunlight with the load during battery-powered operation in eclipse. The larger load determines the heat rejection requirement $Q_X$ per satellite. The term $P_{\rm ch}$ denotes the power allocated to battery charging in sunlight.
\begin{equation}
\begin{aligned}
P_{\rm ch}&=\eta P_{\rm SA}-P_X
\end{aligned}
\end{equation}
\begin{equation}
\begin{aligned}
Q_X&=\max\left\{P_X+(1-\eta)P_{\rm SA}+(1-\eta)P_{\rm ch},\, P_X/\eta\right\}
\end{aligned}
\label{eq:mass-heat-load}
\end{equation}

We assume that both faces of the radiator emit thermal radiation. The radiator has a design temperature $T_{\rm rad}$, an emissivity $\epsilon_{\rm rad}$, and a solar absorptivity $\alpha_{\rm rad}$. Here, $\sigma$ is the Stefan--Boltzmann constant, and $F_{\rm IR}$, $a_E$, and $F_\odot$ denote Earth's infrared flux, Earth's albedo, and the solar flux, respectively~\cite{JAXA2009ThermalControl}. The altitude-dependent factor $\chi(h)=[R_E/(R_E+h)]^2$ scales the heat inputs from Earth's infrared radiation and reflected sunlight. The net heat rejection rate $q_{\rm net}$ is expressed per unit area of one face. The radiator mass $m_{{\rm rad},X}$ accounts for the radiating area of both faces, with $\mu_{\rm rad}$ denoting the mass per unit radiating area.
\begin{equation}
\begin{aligned}
q_{\rm net}(h)={}2\epsilon_{\rm rad}\sigma T_{\rm rad}^4
 -\chi(h)\bigl(\epsilon_{\rm rad}F_{\rm IR}
               +\alpha_{\rm rad}a_E F_\odot\bigr)
 -\alpha_{\rm rad}F_\odot
 \end{aligned}
\end{equation}
\begin{equation}
\begin{aligned}
m_{{\rm rad},X}={}2\mu_{\rm rad}\frac{Q_X}{q_{\rm net}(h)}
\end{aligned}
\label{eq:mass-radiator-sizing}
\end{equation}

\paragraph{Total ionizing dose and allocated mass}

To estimate the total ionizing dose (TID) on each computing satellite, we generate a dose table using the AE8/AP8 trapped particle models and SHIELDOSE-2~\cite{ESASpenvisTrapped,Seltzer1994Shieldose}. The quantity $D_{\rm Si}(h,b)$ denotes the dose that accumulates over the evaluation period at altitude $h$ in silicon behind aluminum shielding of thickness $b$. When $h_d$ falls between adjacent tabulated altitudes $h_i$ and $h_{i+1}$, we linearly interpolate the logarithm of the dose at each shielding thickness using Eq.~\eqref{eq:mass-tid-interpolation} with the weight from Eq.~\eqref{eq:mass-tid-interpolation-weight}.
\begin{equation}
D_{\rm Si}(h_d,b)
= D_{\rm Si}(h_i,b)
  \left[\frac{D_{\rm Si}(h_{i+1},b)}{D_{\rm Si}(h_i,b)}\right]^\theta,
\label{eq:mass-tid-interpolation}
\end{equation}
\begin{equation}
\theta=\frac{h_d-h_i}{h_{i+1}-h_i}.
\label{eq:mass-tid-interpolation-weight}
\end{equation}

At the reference altitude $h_{\rm TID,ref}$ and shielding thickness $b_{\rm ref}$, the reference dose is $D_{\rm ref}=D_{\rm Si}(h_{\rm TID,ref},b_{\rm ref})$. The dose limit is the product of this reference dose and the design factor $f_{\rm TID}$. From the candidate set $\mathcal B$, we select the smallest shielding thickness that satisfies this limit.

\begin{equation}
b_d^\star
=\min\bigl\{b\in\mathcal B\mid D_{\rm Si}(h_d,b)\le f_{\rm TID}D_{\rm ref}\bigr\}.
\label{eq:tid-shielding-mass}
\end{equation}

The shielding mass per computing satellite is $m_{{\rm sh},D}=\rho_{\rm Al}A_{\rm sh}b_d^\star$, where $\rho_{\rm Al}$ is the density of aluminum and $A_{\rm sh}$ is the effective shielding area. Each relay satellite has a shielding mass of $m_{{\rm sh},C}$. For both layers, we apply a mass margin $f_{\rm m}$ to the satellite mass including shielding and round the result up to the nearest multiple of $\Delta_m$. The resulting allocated mass is used to calculate the deployment cost index and the number of satellites per launch.
\begin{equation}
\begin{aligned}
m_{X,0}(h)={}m_{{\rm host},X}+n_{{\rm opt},X}m_{\rm opt}+n_{{\rm RF},X}m_{\rm RF}
  +n_{\rm SA}m_{{\rm wing},X}+n_{\rm bat}m_{\rm pack}+m_{{\rm rad},X}
\end{aligned}
\end{equation}
\begin{equation}
\begin{aligned}
\widetilde m_X={}
\Delta_m\left\lceil\frac{(1+f_{\rm m})(m_{X,0}(h)+m_{{\rm sh},X})}{\Delta_m}\right\rceil
\end{aligned}
\label{eq:mass-allocation}
\end{equation}

The quantities $m_{\rm opt}$, $m_{\rm RF}$, $m_{{\rm wing},X}$, and $m_{\rm pack}$ denote the allocated masses of one optical terminal, one RF terminal, one solar array panel, and one battery pack, respectively. The preliminary satellite mass $m_{X,0}(h)$ excludes shielding and the mass margin.

\paragraph{Single-event effects and spare satellites}
Let $p_d=p_{\rm SEE}(h_d)$ denote the probability that single-event effects (SEE) permanently disable a computing satellite during the evaluation period. The probability that at least $K_d$ satellites remain operational at the end of the period must meet or exceed the reliability target $r_{\rm SEE}$. If satellite losses are independent, we can determine the minimum initial deployment size $G_d$ from the binomial distribution.

\begin{equation}
G_d
= \min\left\{
n\in\mathbb Z_{\ge K_d}\ \middle|\
\sum_{k=K_d}^{n}\binom{n}{k}(1-p_d)^k p_d^{\,n-k}
\ge r_{\rm SEE}
\right\}.
\label{eq:see-reserve-sizing}
\end{equation}

For an initial deployment of $n$ satellites, each term in the sum gives the probability that exactly $k$ remain operational at the end of the evaluation period. The constellation includes $G_d-K_d$ spares. The full count $G_d$, including spares, determines the orbital layout and enters the deployment cost index. Planned computing capacity is based on the required number of operational satellites $K_d$.

\paragraph{Payload capacity by target orbit and number of launches}
For a target orbit at altitude $h$ and inclination $i$, we interpolate published launch vehicle performance data to obtain the payload capacity $\widehat B(h,i)$. For inclinations outside the tabulated range at that altitude, linear extrapolation uses the slope between the two nearest tabulated inclinations. The reference orbit has altitude $h_{\rm ref}$ and inclination $i_{\rm ref}$. We calibrate the model using an orbit with altitude $h_0$, inclination $i_0$, and known payload capacity $B_0$. Equation~\eqref{eq:launch-reference-payload} gives the reference payload capacity $B_{\rm ref}$, and Eq.~\eqref{eq:launch-payload} gives the available payload capacity $B(h,i)$ for each target orbit.

\begin{equation}
B_{\rm ref}=B_0\frac{\widehat B(h_{\rm ref},i_{\rm ref})}{\widehat B(h_0,i_0)},
\label{eq:launch-reference-payload}
\end{equation}
\begin{equation}
B(h,i)=B_{\rm ref}
\frac{\widehat B(h,i)}{\widehat B(h_{\rm ref},i_{\rm ref})}.
\label{eq:launch-payload}
\end{equation}
Dispenser $a$ has $n_a$ mounting positions, a total mass limit $M_a$, and a mass limit $m_{a,\max}$ per position. The maximum number of satellites per launch is
\begin{equation}
s_X=\max_{a:\,\widetilde m_X\le m_{a,\max}}
\min\left\{n_a,\left\lfloor
\frac{\min\{B(h,i),M_a\}}{\widetilde m_X}\right\rfloor\right\}.
\label{eq:launch-loading}
\end{equation}

We exclude any candidate for which no dispenser can accommodate a satellite. In the deployment model, each launch delivers satellites to a single orbital plane. The relay layer has $P_c$ orbital planes with $S_c$ satellites each. The computing layer has $S_D=N_D$ satellites in a single DDSSO plane. The total number of launches is
\begin{equation}
n_{\rm launch}
=P_c\left\lceil\frac{S_c}{s_C}\right\rceil
 +\left\lceil\frac{S_D}{s_D}\right\rceil .
\label{eq:launch-count}
\end{equation}
These calculations supply the coefficients for each candidate's deployment cost index .

\section{Joint Design of Dual-Layer Satellite Constellations}\label{sec3}

\subsection{Constellation candidates and operational decisions}\label{sec3-candidates}

The tuple $c=(h_c,i_c,P_c,S_c,F_c)$ defines a candidate relay constellation with $N_c=P_cS_c$ satellites. The corresponding parameters for a computing constellation are $d=(h_d,G_d,\alpha_d)$. We place the computing satellites at equal angular intervals in a single DDSSO plane, starting at phase $\alpha_d$. The binary variables $y_c$ and $y_d$ indicate whether relay constellation $c$ and computing constellation $d$ are selected, respectively. Each variable equals 1 for the selected candidate in its layer.

Each satellite and GPU has a unique identifier across all candidates. For satellite $j$, we denote its candidate constellation by $c(j)$ if it belongs to the relay layer and by $d(j)$ if it belongs to the computing layer. Computing constellation $d$ carries a total of $n_{{\rm GPU},D}G_d$ GPUs. Here, $j(w)$ denotes the satellite that carries GPU $w$, and $d(w)$ denotes the computing constellation to which that satellite belongs.

Ground sites representing regional demand and satellites in both layers form the nodes of the network. Let $\mathcal J^C$ and $\mathcal J^D$ denote the sets of relay and computing satellites, respectively. Their union $\mathcal J=\mathcal J^C\cup\mathcal J^D$ contains all satellites. Including the set of ground sites $\mathcal G$ gives the full node set $\mathcal N=\mathcal G\cup\mathcal J$. A ground radio link connects a user terminal at a ground site to a relay satellite. An optical intersatellite link connects two satellites.

The physical connection between nodes $i$ and $j$ is denoted by $\ell=\{i,j\}$. A single binary variable $b_{\ell t}$ controls whether the network activates this connection in interval $t$. An active connection supports transmission in both directions, from $i$ to $j$ and from $j$ to $i$. Each directed link $e$ has its own data rate $C_{et}$. The per-hop latency $d^q_{et}$ depends on the direction of transmission and the message type $q$, which distinguishes the input to an inference request from the response carrying the inference result.

Selecting one constellation per layer determines which satellites we deploy and how many. The deployment indicator $v_j$ equals 1 if satellite $j$ belongs to a selected constellation. GPU $w$ can accept requests in interval $t$ only if it belongs to the selected computing constellation and meets the equipment and power requirements for inference in that interval. The availability indicator $\eta_{wt}$ equals 1 when both conditions hold. Equation~\eqref{eq:relay-count} gives the number of relay satellites $N_C$, and Eq.~\eqref{eq:compute-count} gives the number of computing satellites $N_D$. Equation~\eqref{eq:satellite-deployment} defines $v_j$, and Eq.~\eqref{eq:gpu-availability} defines $\eta_{wt}$.

\begin{equation}
N_C=\sum_{c\in\mathcal C}N_c y_c,
\label{eq:relay-count}
\end{equation}
\begin{equation}
N_D=\sum_{d\in\mathcal D}G_d y_d,
\label{eq:compute-count}
\end{equation}
\begin{equation}
v_j=
\begin{cases}
y_{c(j)},& j\in\mathcal J^C,\\
y_{d(j)},& j\in\mathcal J^D,
\end{cases}
\label{eq:satellite-deployment}
\end{equation}
\begin{equation}
\eta_{wt}=a_{wt}y_{d(w)}.
\label{eq:gpu-availability}
\end{equation}

The upper bounds $N_{C,\max}$ and $N_{D,\max}$ limit the number of satellites in the relay and computing layers, respectively. The input parameter $a_{wt}$ equals 1 if GPU $w$ meets the equipment and power requirements for inference in interval $t$. For each candidate, we use the satellite positions to determine whether the geometry permits connection $\ell$ in that interval and record the result in $V_{\ell t}$. The data rate $C_{et}$ of each directed link $e$ is a model input. Together with the satellite positions, message size, and receiver processing time, it determines the per-hop latency $d^q_{et}$, which is computed before optimization.

The operational variables specify which regions the selected constellations serve and which connections and GPUs they use. In interval $t$, $u_{gt}$ equals 1 if the network admits all requests from region $g$, and $b_{\ell t}$ equals 1 if the network activates connection $\ell$. Let $\lambda_{gwt}$ denote the rate at which the network assigns admitted requests from region $g$ to GPU $w$. For these requests, $f^{\rm in}_{egwt}$ and $f^{\rm out}_{egwt}$ denote the rates at which inputs and responses traverse directed link $e$, respectively. Summing the rates from all regions gives the total request rate $\lambda_{wt}$ at GPU $w$.

The variable $z_{wt}$ provides a piecewise linear approximation to the product of the request rate and the mean GPU sojourn time. This term accounts for both queueing and GPU service time in the constraint on mean end-to-end latency. The regional service requirements and the limit on mean end-to-end latency constrain these operational decisions.

\subsection{Multiobjective mixed-integer linear programming}\label{sec3-milp}
The MILP selects one constellation per layer and determines which regions to serve, how to route requests and responses, and how to assign requests to GPUs. The first objective maximizes total useful computation $A=F_{\rm req}N_{\rm req}$, where $F_{\rm req}$ denotes the useful computation per request and $N_{\rm req}$ denotes the number of admitted requests as defined in Eq.~\eqref{eq:sec2-admitted-requests}. The second objective minimizes the deployment cost index $J_{\rm cost}$ for the two selected constellations. Equation~\eqref{eq:sec2-resource} gives the index for each candidate. We compare these objectives across designs that meet both service requirements.

Equation~\eqref{eq:joint-milp} gives the MILP formulation. Here, $g$ denotes the region that originates an inference request, and $g'$ denotes any other ground region. To prevent the network from routing a request or its response through another ground site, we set both flows to zero on every link incident on $g'$. The flow conservation equations use the indicator function $\mathbf{1}_{\{\cdot\}}$ to identify the source and destination of each request and response. This function equals 1 when the enclosed condition holds and 0 otherwise.

{\small
\setlength{\jot}{4pt}

\let\milpsum\sum
\renewcommand{\sum}{\milpsum\nolimits}

\begin{subequations}\label{eq:joint-milp}
\begin{alignat}{2}
(\mathrm{MILP}) &\quad \min\;(-A,J_{\rm cost}),
&&\label{eq:milp-objectives}\\*
\text{s.t.} &\quad J_{\rm cost}
 =\sum_c J_{{\rm cost},c} y_c+\sum_d J_{{\rm cost},d} y_d,
&&\notag\\[.35em]
&\quad \sum_c y_c=1,
&&\label{eq:milp-constellation-selection}\\*
&\quad \sum_d y_d=1,
&&\notag\\*
&\quad N_C\le N_{C,\max},
&&\notag\\*
&\quad N_D\le N_{D,\max},
&&\notag\\*
&\quad y_c+y_d\le 1,
&&\quad \forall(c,d)\in\mathcal I,\notag\\[.35em]
&\quad b_{\ell t}\le V_{\ell t},
&&\quad \forall\ell,t,\label{eq:milp-link-activation}\\*
&\quad b_{\ell t}\le v_j,
&&\quad \forall\ell,t,\ j\in\ell\cap\mathcal J,\notag\\*
&\quad \sum_{\ell\in\delta_{\rm RF}(j)}b_{\ell t}\le K_j^{\rm RF}v_j,
&&\quad \forall j\in\mathcal J^C,\ t,\notag\\*
&\quad \sum_{\ell\in\delta_{\rm opt}(j)}b_{\ell t}\le K_j^{\rm opt}v_j,
&&\quad \forall j\in\mathcal J,\ t,\notag\\*
&\quad \sum_{\ell\in\delta(g)}b_{\ell t}=u_{gt},
&&\quad \forall g,t,\notag\\[.35em]
&\quad \sum_t\Delta_t\Lambda_{gt}u_{gt}\ge\tau\sum_t\Delta_t\Lambda_{gt},
&&\quad \forall g,\label{eq:milp-service-capacity}\\*
&\quad \sum_w\lambda_{gwt}=\Lambda_{gt}u_{gt},
&&\quad \forall g,t,\notag\\*
&\quad \lambda_{wt}=\sum_g\lambda_{gwt},
&&\quad \forall w,t,\notag\\*
&\quad D_{wt}\lambda_{wt}\le\rho_{\max}\eta_{wt},
&&\quad \forall w,t,\notag\\*
&\quad \sum_w\lambda_{wt}
 \le\frac{n_{{\rm GPU},D}\rho_{\max}}{S}\sum_d K_d y_d,
&&\quad \forall t,\notag\\[.35em]
&\quad \sum_{e\in\delta^+(n)}f^{\rm in}_{egwt}
 -\sum_{e\in\delta^-(n)}f^{\rm in}_{egwt}
 =\lambda_{gwt}(\mathbf{1}_{n=g}-\mathbf{1}_{n=j(w)}),
&&\quad \forall n,g,w,t,\label{eq:milp-traffic-flow}\\*
&\quad \sum_{e\in\delta^+(n)}f^{\rm out}_{egwt}
 -\sum_{e\in\delta^-(n)}f^{\rm out}_{egwt}
 =\lambda_{gwt}(\mathbf{1}_{n=j(w)}-\mathbf{1}_{n=g}),
&&\quad \forall n,g,w,t,\notag\\*
&\quad 0\le f^q_{egwt}\le\lambda_{gwt},
&&\quad
 \begin{aligned}[t]
 &\forall e,g,w,t,\\
 &q\in\{\mathrm{in},\mathrm{out}\},
 \end{aligned}\notag\\*
&\quad f^q_{egwt}=0,
&&\quad
 \begin{aligned}[t]
 &\forall g,w,t,\ q\in\{\mathrm{in},\mathrm{out}\},\\
 &g'\in\mathcal G\setminus\{g\},\\
 &e\in\delta^+(g')\cup\delta^-(g'),
 \end{aligned}\notag\\*
&\quad \sum_{g,w}
 \bigl(B^{\rm in}f^{\rm in}_{egwt}+B^{\rm out}f^{\rm out}_{egwt}\bigr)
 \le\gamma C_{et}b_{\ell(e)t},
&&\quad \forall e,t,\notag\\[.35em]
&\quad z_{wt}\ge s_{wtk}D_{wt}\lambda_{wt}+\beta_{wtk}\eta_{wt},
&&\quad \forall w,t,\ k=0,...,K-1\label{eq:milp-delay}\\*
&\quad 0\le z_{wt}\le R^{\rm cap}_{wt}\lambda_{wt},
&&\quad \forall w,t,\notag\\*
&\quad \begin{aligned}[t]
 &\sum_t\Delta_t\biggl[
 \sum_{e,g,w}
 \bigl(d^{\rm in}_{et}f^{\rm in}_{egwt}+d^{\rm out}_{et}f^{\rm out}_{egwt}\bigr) +\sum_w z_{wt}\biggr]\le L_{\max}N_{\rm req},
 \end{aligned}
&&\notag\\[.35em]
&\quad y_c,y_d,u_{gt},b_{\ell t}\in\{0,1\},
&&\quad \forall c,d,g,\ell,t,\label{eq:milp-variable-domains}\\*
&\quad \lambda_{gwt},\lambda_{wt},z_{wt}\ge0,
&&\quad \forall g,w,t.\notag
\end{alignat}
\end{subequations}
}

\paragraph{Constellation selection and link activation}
The equality following the objectives in Eq.~\eqref{eq:milp-objectives} sums the deployment cost indices of the two selected candidates. The selection constraints in Eq.~\eqref{eq:milp-constellation-selection} require the binary selection variables to sum to 1 in each layer, so the model selects exactly one relay constellation and one computing constellation. Each layer has its own deployment limit on the satellite count $N_C$ or $N_D$. The set $\mathcal I$ includes all candidate pairs that violate the minimum separation between layers. The separation constraint prevents the model from selecting both members of any such pair.

Under Eq.~\eqref{eq:milp-link-activation}, the network can activate a connection only if $V_{\ell t}=1$ for the interval in question. We precompute this indicator using the minimum elevation angle for ground radio links and the maximum range and minimum clearance above Earth's surface for optical intersatellite links. Every satellite on the connection must also belong to a deployed constellation. Let $\delta_{\rm RF}(j)$ and $\delta_{\rm opt}(j)$ denote the sets of ground radio links and optical intersatellite links incident on satellite $j$, respectively. The number of ground beams $K_j^{\rm RF}$ and the number of optical terminals $K_j^{\rm opt}$ on each satellite limit how many links of each type can operate simultaneously. The number of active links in $\delta(g)$, the set of radio links incident on region $g$, equals $u_{gt}$. The network therefore assigns exactly one ground link to each region whose requests it admits in that interval and none to the other regions.

\paragraph{Request admission and computing capacity}
For each region, we multiply the admitted request rate $\Lambda_{gt}u_{gt}$ by the interval duration $\Delta_t$ and sum over all intervals to obtain the number of admitted requests. Equation~\eqref{eq:milp-service-capacity} requires the network to admit at least a fraction $\tau$ of all requests from each region. The assignment constraint for each region allocates its entire admitted request rate to GPUs. The aggregation constraint for each GPU sums the loads that all regions assign to it.

The positive input parameter $D_{wt}$ gives the mean service time of GPU $w$ in interval $t$. The utilization constraint in Eq.~\eqref{eq:milp-service-capacity} caps the utilization of each available GPU at $\rho_{\max}$ and assigns no load to unavailable GPUs. The planned capacity of the computing layer limits the total request rate across all GPUs. At the reference GPU service time $S$, each satellite has a planned processing rate of $n_{{\rm GPU},D}\rho_{\max}/S$. To calculate the planned capacity of the layer, we multiply this rate by $K_d$, the number of operational satellites the selected computing constellation requires. The initial satellite count $G_d$, including spares, determines the orbital layout and affects both link feasibility and the deployment cost index.

\paragraph{Request and response flows}
Under the input flow conservation constraint in Eq.~\eqref{eq:milp-traffic-flow}, region $g$ sends inputs at rate $\lambda_{gwt}$, and satellite $j(w)$, which hosts the assigned GPU, receives them at the same rate. The response flow conservation constraint reverses the endpoints. Each intermediate node has zero net outflow for each message type, so the model can choose separate intersatellite paths for inputs and responses. On each directed link, the flow rate for either message type must lie between zero and the request rate $\lambda_{gwt}$ assigned to that GPU. Neither flow can traverse a directed link incident on any other ground region $g'$.

To calculate the traffic load on each directed link, we multiply the input and response flow rates by their respective message sizes and sum the products over all regions and GPUs. The data rate constraint limits the load on an active link to its usable data rate $\gamma C_{et}$ and forces the load on an inactive link to zero.

\paragraph{Mean end-to-end latency}
The end-to-end latency of an admitted request includes the time to transmit the input to the computing satellite, the queueing and service times at the GPU, and the time to return the response to the originating region. Equation~\eqref{eq:mean-end-to-end-latency} gives the mean end-to-end latency over the $N_{\rm req}$ requests that the network admits during the evaluation period.

\begin{equation}
L_{\rm avg}
=\frac{1}{N_{\rm req}}\sum_t\Delta_t
\left[
  \sum_{e,g,w} d^{\rm in}_{et} f^{\rm in}_{egwt}
  +\sum_w z_{wt}
  +\sum_{e,g,w} d^{\rm out}_{et} f^{\rm out}_{egwt}
\right].
\label{eq:mean-end-to-end-latency}
\end{equation}

For each communication term, we multiply the latency of each hop by the request rate through that hop and sum the products. The GPU term $z_{wt}$ provides a piecewise linear approximation to the mean GPU sojourn time weighted by the request rate $\lambda_{wt}$. For GPU utilization $\rho=\lambda D$, multiplying Eq.~\eqref{eq:v51-mg1} by the request rate gives the weighted sojourn time in Eq.~\eqref{eq:rate-weighted-latency}, where Eq.~\eqref{eq:service-second-moment-ratio} defines $\kappa$.

\begin{equation}
 \phi_\kappa(\rho)=\lambda R(\lambda)
=\rho+\frac{\kappa\rho^2}{2(1-\rho)},
\label{eq:rate-weighted-latency}
\end{equation}
\begin{equation}
\kappa=\frac{m_2}{D^2}.
\label{eq:service-second-moment-ratio}
\end{equation}

Because the weighted sojourn time is convex in utilization, the secant between two adjacent utilization breakpoints gives an upper bound throughout that interval. For each secant, we precompute the slope $s_{wtk}$ and intercept $\beta_{wtk}$. The secant constraints in Eq.~\eqref{eq:milp-delay} require $z_{wt}$ to equal or exceed the value of every secant at the current utilization. The upper bound on GPU sojourn time ensures that a GPU contributes zero latency when it receives no requests.
The mean end-to-end latency constraint limits the sum of communication and computing delays, weighted by interval duration, to $L_{\max}N_{\rm req}$. For $N_{\rm req}>0$, the definition in Eq.~\eqref{eq:mean-end-to-end-latency} makes this condition equivalent to $L_{\rm avg}\le L_{\max}$.

\paragraph{Variable domains}
Equation~\eqref{eq:milp-variable-domains} defines the binary variables $y_c$ and $y_d$ for constellation selection, $u_{gt}$ for request admission, and $b_{\ell t}$ for link activation. The request rates $\lambda_{gwt}$ and $\lambda_{wt}$, the link flow rates $f^q_{egwt}$, and the latency variable $z_{wt}$ are nonnegative continuous variables. The flow bounds in Eq.~\eqref{eq:milp-traffic-flow} specify the domain of the link flow rates.

\section{Case Studies}\label{sec4}

\subsection{LLM inference workload and simluation setup}\label{sec4-workload}

We tested whether the two constellations could jointly provide enough ground access and computing capacity to serve a specified LLM workload. The baseline simulation modeled BF16 inference with Llama~3.2~3B Instruct~\cite{Meta2024Llama32}. Each request comprised 512 input tokens and 256 output tokens. In the model, each computing satellite carried two H100 SXM 80~GB GPUs. Each GPU ran its own copy of the model and processed one request at a time. This configuration allowed us to estimate both the maximum request rate and the mean waiting time at that rate using the same service model.

The GPU service time $S$ spans the interval from the start of input processing to the generation of the final output token. The latency model accounts separately for the time spent waiting for a GPU and the time needed to transmit the input and response.

% The reference benchmark used Llama 3.1 8B Instruct, whereas the simulated workload uses Llama 3.2 3B Instruct.
To choose a reference value for $S$, we drew on an NVIDIA NIM benchmark for Llama~3.1~8B Instruct on a single H100 80~GB GPU. With one request at a time and 1,000 tokens each for input and output, the benchmark reported a time to first token of 27.36~ms and a mean intertoken interval of 6.52~ms~\cite{NVIDIANIM18Performance}. Adding 255 such intervals to the time to first token gives approximately 1.69~s for 256 output tokens. We used the rounded estimate of $S=1.7$~s as a modeling assumption for the Llama~3.2~3B Instruct workload.

A constant GPU service time implies $m_2=S^2$ in Eq.~\eqref{eq:v51-mg1}. At the GPU utilization limit of $\rho_{\max}=0.75$, the mean waiting time is 2.55~s and the mean GPU sojourn time, including service, is 4.25~s. Throughout the one-year evaluation, the sojourn time at the utilization limit served as the computing delay. This leaves at most 0.75~s of the 5~s latency budget for the round trip through the network.

A total demand of 3,000~requests/s was distributed equally among 74 representative ground sites, including sites in polar regions and at sea. Over 365 days, we evaluated satellite positions and connectivity at one-minute intervals, for a total of 525,600 intervals. The constellation had to serve at least 50\% of annual demand in every region. We report the overall fraction of demand served because, with fixed token counts and regional request rates, this fraction is proportional to total useful computation. Table~\ref{tab:annual-inputs} summarizes the main inputs.

\begin{table}[!htbp]
\centering
\footnotesize
\renewcommand{\arraystretch}{1.20}
\caption{Baseline inputs for the one-year evaluation of inference services.}
\label{tab:annual-inputs}
\begin{tabularx}{\columnwidth}{@{}>{\raggedright\arraybackslash}p{.42\columnwidth}>{\raggedright\arraybackslash}X@{}}
\toprule
\textbf{Parameter} & \textbf{Value} \\
\midrule
Inference model and precision & Llama~3.2~3B Instruct, BF16 \\
Tokens per request & 512 input, 256 output \\
Message size & 32,768~bits each for input and response \\
GPUs per computing satellite ($n_{{\rm GPU},D}$) & Two H100 SXM 80~GB GPUs \\
GPU service time per request & 1.7~s \\
Ground demand & 3,000~requests/s distributed equally among 74 sites \\
Evaluation period and sampling interval & 365 days at one-minute intervals \\
\bottomrule
\end{tabularx}
\end{table}

Table~\ref{tab:annual-bounds} lists the parameters for the service, link, and deployment constraints in Eqs.~\eqref{eq:milp-constellation-selection}--\eqref{eq:milp-delay} and the search ranges for the candidate constellations.

\begin{table}[!htbp]
\centering
\footnotesize
\setlength{\tabcolsep}{4pt}
\renewcommand{\arraystretch}{1.15}
\caption{Constraints and search ranges for the baseline case.}
\label{tab:annual-bounds}
\begin{tabularx}{\columnwidth}{@{}>{\raggedright\arraybackslash}p{.44\columnwidth}l>{\raggedright\arraybackslash}X@{}}
\toprule
\textbf{Parameter} & \textbf{Symbol} & \textbf{Value} \\
\midrule
\multicolumn{3}{@{}l}{\textit{Service and computation}} \\
Minimum fraction of annual demand served per region & $\tau$ & $50\%$ \\
Maximum mean end-to-end latency for admitted requests & $L_{\max}$ & $5$~s \\
Maximum GPU utilization & $\rho_{\max}$ & $75\%$ \\
Maximum mean GPU sojourn time & $R^{\rm cap}_{wt}$ & $4.25$~s \\
Utilization breakpoints for the secant approximation & $\rho_k$ &
  $0,\ 0.20,\ 0.40,\ 0.60,\ 0.70,\ 0.75$ \\
\addlinespace
\multicolumn{3}{@{}l}{\textit{Communication links and separation distances}} \\
Minimum elevation angle for ground RF links & & $40^\circ$ \\
Simultaneous ground beams per relay satellite & $K_j^{\rm RF}$ & 1 \\
Simultaneous optical intersatellite links per satellite & $K_j^{\rm opt}$ & Up to 4 \\
Maximum optical intersatellite link range & & $8{,}000$~km \\
Clearance of optical paths above Earth's surface & & At least $100$~km \\
Minimum intersatellite separation & & $1$~km \\
Data rate per direction & $C_{et}$ &
  $5$~Mbit/s for ground RF links, $1$~Gbit/s for optical intersatellite links \\
Maximum link utilization & $\gamma$ & $80\%$ \\
\addlinespace
\multicolumn{3}{@{}l}{\textit{Search ranges and deployment limits}} \\
Relay and computing altitudes & $h_c,\ h_d$ &
  $500$--$2{,}000$~km in $10$~km steps \\
Relay orbit inclination & $i_c$ &
  $50^\circ$--$150^\circ$ in $0.25^\circ$ steps \\
Relay orbital planes & $P_c$ & 1--30 \\
Relay satellites per plane & $S_c$ & 3--24 \\
Walker phasing parameter & $F_c$ & $0,1,\ldots,P_c-1$ \\
Computing orbital planes & & One DDSSO plane \\
Maximum satellites per layer & $N_{C,\max},\ N_{D,\max}$ &
  1,000 relay satellites, 4,000 computing satellites \\
Payload capacity to the reference orbit & $B_{\rm ref}$ &
  $11.81$~t ($500$~km, $97.4^\circ$) \\
Annual dose limit for computing satellites & $f_{\rm TID}D_{\rm ref}$ & $1.195$~krad(Si) \\
\bottomrule
\end{tabularx}
\end{table}

With up to 30 planes and 24 satellites per plane, the largest candidate relay constellation had 720 satellites. At the maximum altitude and minimum elevation angle, access to both poles required inclinations of approximately $75.67^\circ$--$104.33^\circ$. We screened computing orbits on the 500--2,000~km altitude grid. At 1,400~km and above, even the thickest shielding in the dose table failed to meet the dose limit. From 1,330 to 1,390~km, the allocated mass of a shielded satellite exceeded the capacity of every standard dispenser in the model. This screening left 83 candidate altitudes from 500 to 1,320~km. At each altitude, we evaluated 38 levels of computing capacity, using the minimum number of computing satellites required for each level.

At the utilization limit, each computing satellite can serve $n_{{\rm GPU},D}\rho_{\max}/S$ requests per second, or approximately 0.882~requests/s. With a request rate of $\lambda_{\rm reg}=3{,}000/74$~requests/s per region, the minimum number of computing satellites needed to serve $i$ regions simultaneously is
\begin{equation}
K_d=\left\lceil\frac{i\lambda_{\rm reg}S}{n_{{\rm GPU},D}\rho_{\max}}\right\rceil.
\end{equation}

Serving all 74 regions simultaneously requires 3,400 computing satellites. To serve all demand, the network must also assign a visible relay satellite to each region in every interval and route inputs to the computing layer and responses back to the ground.

The computing hardware on each satellite was allocated 32.61~kg and 2,550~W. These values follow from scaling the maximum mass and power of a terrestrial DGX H100 by the ratio of the GPU counts, $2/8$~\cite{NVIDIADGXH100Specs}. To estimate launch capacity, we calibrated the relative changes in payload given in the Falcon~9 Block~2 performance tables against a published estimate for a partially reusable Block~5~\cite{SpaceXFalcon9Performance2009,PolarisFalcon9Payload}. Both the payload limit for the target orbit and the loading limits of standard dispensers constrained the number of satellites per launch~\cite{SpaceXFalconPayloadGuide2025}.

\subsection{Trade-off between demand served and deployment cost}\label{sec4-frontier}

\begin{figure}[!htbp]
\centering
\sbox{\AltitudeMassGraphic}{%
  \includegraphics[width=\PaperFigureWidth]{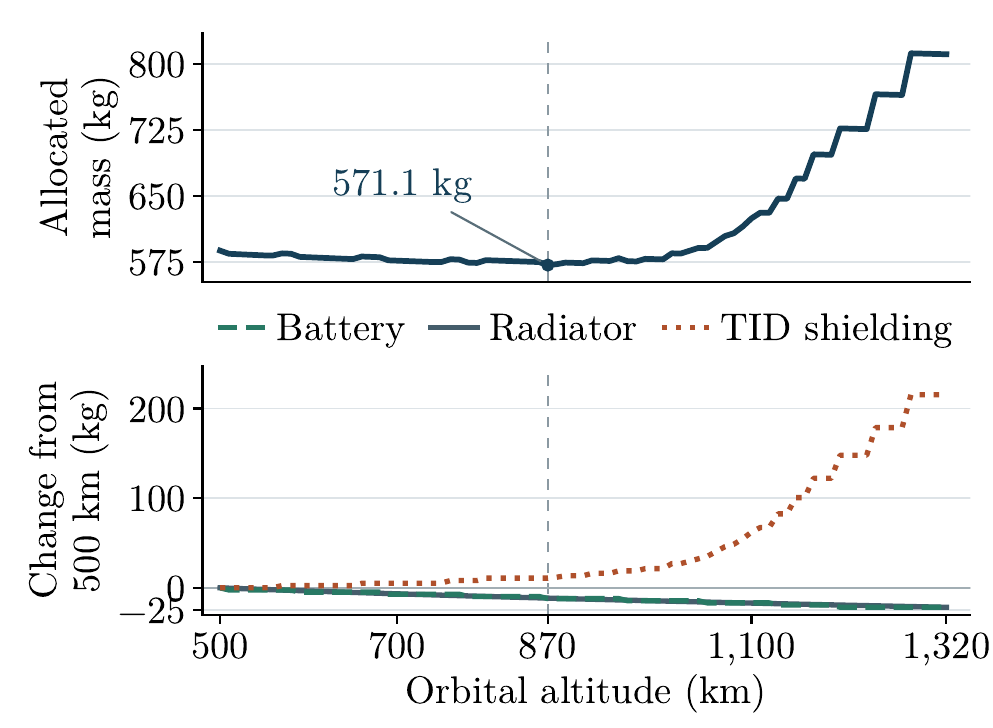}%
}
\begin{lrbox}{\ParetoFigure}
\begin{minipage}[t]{\PaperFigureWidth}
\vspace{0pt}
\centering
\vbox to \ht\AltitudeMassGraphic{%
  \vfil
  \hbox{\includegraphics[width=\linewidth]{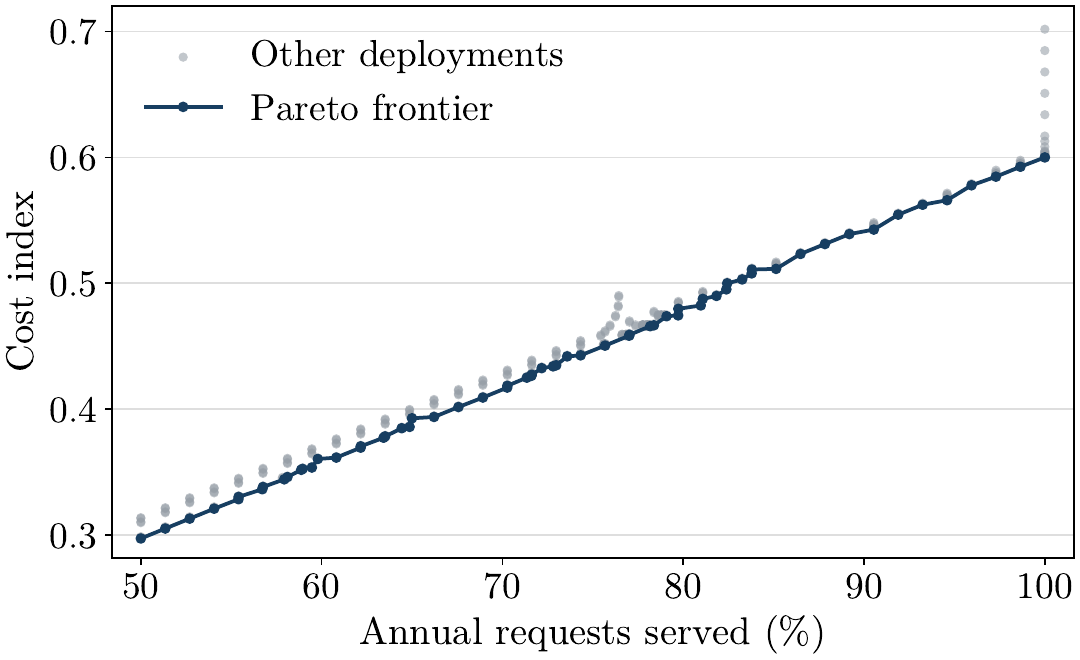}}%
  \vfil
}
\caption{Fraction of annual demand served and deployment cost index .}
\label{fig:annual-pareto}
\end{minipage}
\end{lrbox}
\usebox{\ParetoFigure}\hfill%
\begin{minipage}[t]{\PaperFigureWidth}
\vspace{0pt}
\centering
\usebox{\AltitudeMassGraphic}
\caption{Allocated mass and changes in component masses of a computing satellite as a function of altitude.}
\label{fig:ddsso-mass-altitude}
\end{minipage}
\par\medskip
\begin{lrbox}{\ConstellationFigure}
\begin{minipage}{\linewidth}
\centering
\includegraphics[width=\linewidth]{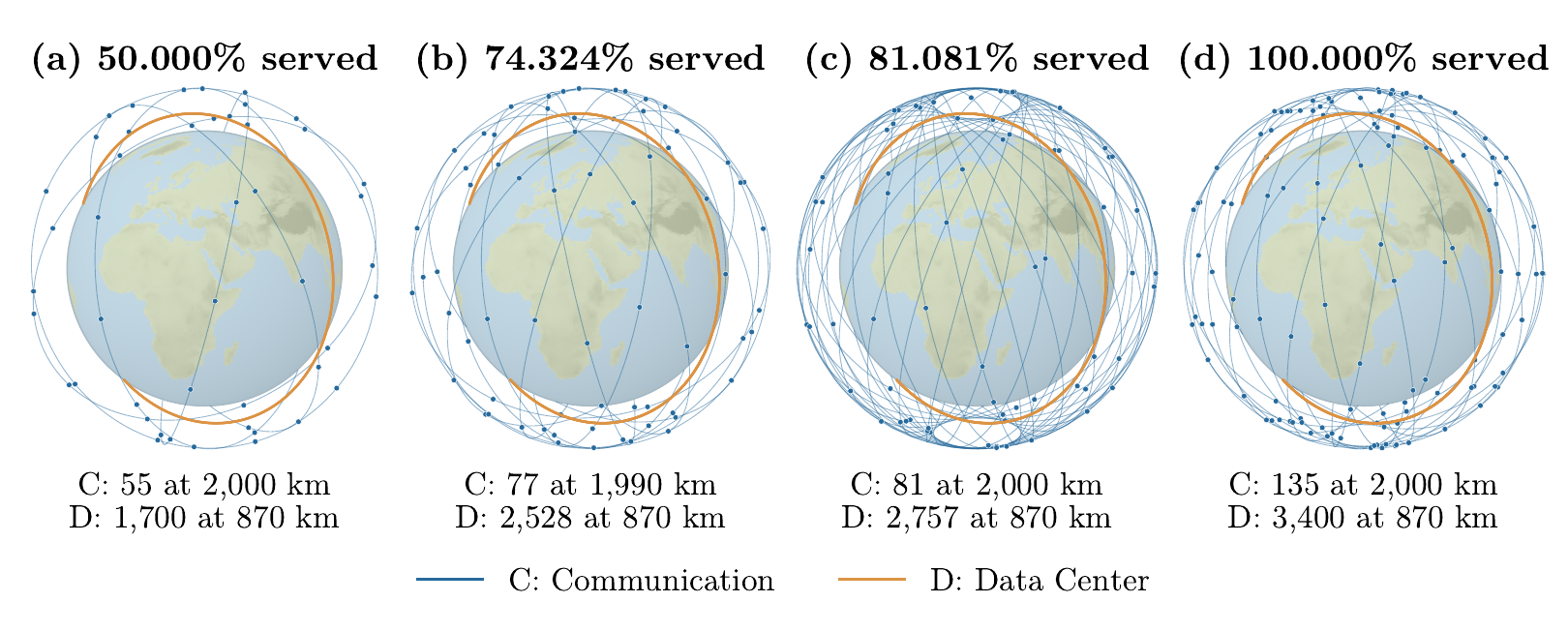}
\caption{Constellations serving various annual demand levels.}
\label{fig:annual-representative}
\end{minipage}
\end{lrbox}
\usebox{\ConstellationFigure}
\end{figure}

We verified the operating schedules of selected pairs of relay and computing constellations at one-minute intervals over the full year. For each demand target, HiGHS solved a reduced MILP that selected the verified pair with the lowest deployment cost index among those meeting the target. Following the $\varepsilon$-constraint method~\cite{MesquitaCunha2023Epsilon}, we progressively raised the lower bound on the fraction of demand served in Eq.~\eqref{eq:sec2-coverage}. At every target, the objective was to minimize the dimensionless deployment cost index in Eq.~\eqref{eq:sec2-resource}. The MILP required every design to serve at least 50\% of annual demand in each region and to keep mean end-to-end latency at or below 5~s. The blue points in Fig.~\ref{fig:annual-pareto} represent the 63 nondominated pairs of objective values obtained from verified configurations. Along this frontier, the deployment cost index rose as the fraction of demand served increased.

Table~\ref{tab:annual-representative} lists the verified design with the lowest deployment cost index for each of ten targets from 50\% to 100\% of annual demand. The latency column gives the mean end-to-end latency for admitted requests. Figure~\ref{fig:annual-representative} shows the designs that served 50.00\%, 74.32\%, 81.08\%, and 100.00\% of demand. To assess optimality at each target, we took the cost index of the reported configuration as an upper bound on the minimum attainable value. A relaxation that retained necessary conditions for ground access and computing capacity provided a lower bound. The relaxation considered 10,778,868 candidate relay constellations and used the minimum number of satellites for each candidate computing constellation~\cite{LeeHo2023Reconfiguration}. The optimality gap is the difference between the upper and lower bounds divided by the upper bound.

All ten configurations placed the computing satellites at 870~km. When we kept the same launch model and imposed a stricter dose limit of $D_{\rm ref}$, the computing altitude was 810~km for all ten configurations. Raising the limit to the baseline value of $1.25D_{\rm ref}$ reduced the required aluminum shielding at 870~km from 5 to 4~mm. Both architectures therefore required 4~mm of shielding and accommodated 17 satellites per launch. Shorter eclipses at 870~km reduced the battery requirement by one pack per satellite and lowered the radiator mass. The allocated mass per computing satellite fell from 577 to 572~kg.
% Author check: The original text reports a decrease from 0.601 to 0.599 (approximately 0.23%). The value 0.599952 reported later rounds to 0.600. Please verify the percentage using both unrounded values.
At full demand, the deployment cost index  fell by approximately 0.23\% from 0.601. The satellite and launch counts remained unchanged.

\begin{table}[!htbp]
\centering
\footnotesize
\setlength{\tabcolsep}{2pt}
\renewcommand{\arraystretch}{1.15}
\caption{Constellation designs and performance by fraction of annual demand served.}
\label{tab:annual-representative}
\begin{tabular*}{\columnwidth}{@{\extracolsep{\fill}}rrrrrr@{}}
\toprule
\shortstack[r]{Demand\\served (\%)}
& \shortstack[r]{Relay satellites\\Count / altitude (km)}
& \shortstack[r]{Computing satellites\\Count / altitude (km)}
& \shortstack[r]{Mean\\latency (s)}
& \shortstack[r]{Cost\\index}
& \shortstack[r]{Optimality\\gap (\%)} \\
\midrule
\textbf{50.00} & 55 / 2,000 & 1,700 / 870 & 4.67 & 0.297 & 0.84 \\
55.41 & 63 / 2,000 & 1,884 / 870 & 4.67 & 0.330 & 1.42 \\
60.81 & 63 / 2,000 & 2,068 / 870 & 4.67 & 0.362 & 1.13 \\
67.57 & 75 / 1,960 & 2,298 / 870 & 4.69 & 0.402 & 1.02 \\
74.32 & 77 / 1,990 & 2,528 / 870 & 4.68 & 0.443 & 1.25 \\
81.08 & 81 / 2,000 & 2,757 / 870 & 4.92 & 0.488 & 2.25 \\
85.14 & 117 / 2,000 & 2,895 / 870 & 4.72 & 0.511 & 2.17 \\
90.54 & 117 / 2,000 & 3,079 / 870 & 4.72 & 0.543 & 1.88 \\
94.59 & 117 / 2,000 & 3,217 / 870 & 4.72 & 0.566 & 1.73 \\
\textbf{100.00} & 135 / 2,000 & 3,400 / 870 & 4.72 & 0.600 & 2.02 \\
\bottomrule
\end{tabular*}
\end{table}

The design that served 50\% of demand used 55 relay satellites and 1,700 computing satellites to process an annual average of 1,500~requests/s. The design that served all demand used 3,400 computing satellites to process 3,000~requests/s and 135 relay satellites to provide ground access to all 74 regions every minute. At lower service levels, the same relay satellite was sometimes the only one visible from several regions at once. Its single ground beam could serve only one of those regions at a time.

Table~\ref{tab:annual-relay-orbits} gives the relay orbit parameters for the same ten designs. The three designs that served 85.14--94.59\% of demand all used 117 relay satellites at an altitude of 2,000~km and an inclination of $75.75^\circ$. Across these designs, the number of computing satellites rose from 2,895 to 3,217 as the fraction of demand served increased. Figure~\ref{fig:annual-representative} compares the orbital configurations of the two layers at four service levels.

\begin{table}[!htbp]
\centering
\footnotesize
\setlength{\tabcolsep}{2pt}
\renewcommand{\arraystretch}{1.15}
\caption{Relay orbit parameters by fraction of annual demand served.}
\label{tab:annual-relay-orbits}
\begin{tabular*}{\columnwidth}{@{\extracolsep{\fill}}rrrrrr@{}}
\toprule
\shortstack[r]{Demand\\served (\%)}
& \shortstack[r]{Altitude\\$h_c$ (km)}
& \shortstack[r]{Inclination\\$i_c$ ($^\circ$)}
& \shortstack[r]{Orbital planes\\$P_c$}
& \shortstack[r]{Satellites per plane\\$S_c$}
& \shortstack[r]{Walker phasing\\$F_c$} \\
\midrule
\textbf{50.00} & 2,000 & 104 & 5 & 11 & 2 \\
55.41 & 2,000 & 76 & 7 & 9 & 2 \\
60.81 & 2,000 & 76 & 7 & 9 & 2 \\
67.57 & 1,960 & 90 & 5 & 15 & 4 \\
74.32 & 1,990 & 104 & 11 & 7 & 10 \\
81.08 & 2,000 & 76 & 27 & 3 & 8 \\
85.14 & 2,000 & 75.75 & 13 & 9 & 10 \\
90.54 & 2,000 & 75.75 & 13 & 9 & 10 \\
94.59 & 2,000 & 75.75 & 13 & 9 & 10 \\
\textbf{100.00} & 2,000 & 100 & 15 & 9 & 3 \\
\bottomrule
\end{tabular*}
\end{table}

Among the designs that served all demand, the one with the lowest deployment cost index  placed 135 relay satellites in 15 planes of nine satellites each. A second design with 133 relay satellites in 19 planes of seven satellites each also served all demand with the same computing layer. Applying payload limits separately to each target plane gave 215 launches for the first design and 219 for the second. The arrangement of relay planes can thus affect the launch count even when ground access and computing capacity remain the same.

To assess how altitude affected computing satellite mass, we considered the orbits from 500 to 1,320~km that satisfied both the baseline dose limit of $1.25D_{\rm ref}$ and the launch loading constraints (Fig.~\ref{fig:ddsso-mass-altitude}). The upper panel shows the allocated mass with the mass margin applied, before rounding up. The lower panel shows changes in battery, radiator, and shielding mass relative to the 500~km reference orbit. At 870~km, battery and radiator masses decreased by 12.00 and 11.46~kg, respectively, while shielding mass increased by 10.80~kg. The unrounded allocated mass reached its minimum of 571.13~kg at this altitude. At higher altitudes, the increase in shielding mass generally outweighed the savings in battery and radiator mass, raising the total mass.

For the constellation design that served all demand, we estimated payload capacities of 8.33~t to the relay orbit (2,000~km, $100^\circ$) and 10.73~t to the computing orbit (870~km, $98.90^\circ$). The standard dispensers could accommodate up to 33 relay satellites or 17 computing satellites per launch. Applying Eq.~\eqref{eq:launch-count} gives 15 launches for the relay layer and 200 for the computing layer, for a total of 215.

\subsection{GPU service time and mean end-to-end latency}\label{sec4-workload-impact}

The model predicted mean end-to-end latencies of 4.67--4.92~s for the ten constellation designs in Table~\ref{tab:annual-representative}. The total communication delay ranged from 0.418 to 0.665~s. It reached 0.665~s for the constellation that served 81.081\% of demand and fell to 0.471~s for the constellation that served all demand. These two designs differed in the arrangement of their relay planes and the routes to the computing layer.

GPU service time affects both the required computing capacity and the time available for communication. Suppose a change in workload or execution settings increases the GPU service time per request from 1.7 to 2.0~s. At a utilization limit of 75\%, the number of computing satellites needed to serve 3,000~requests/s rises from 3,400 to 4,000. At this utilization, the mean GPU sojourn time reaches 5.0~s, leaving no time for communication. These values resulted from varying only the service time in the capacity and queueing equations. For workloads with longer service times, the same formulation can compare designs that add GPUs to reduce utilization with designs that adjust the number of computing satellites, the admitted request rate, or the latency limit.

\subsection{Computing satellite availability and service continuity}\label{sec4-reliability}

We modeled the effects of radiation on computing satellites separately for total ionizing dose (TID) and single-event effects (SEE)~\cite{ECSS2025RadiationHardness}. The shielding needed to limit TID contributes to both the allocated mass per satellite and the deployment cost index. Previous studies have examined radiation-induced failures in low Earth orbit constellations and spare computing capacity in orbital data centers~\cite{novak2023resilience,turyshev2026operations}. Even with shielding, single-event effects can cause permanent satellite failures. Each scenario therefore specified an annual probability of loss at each altitude. The initial deployment included spare computing satellites to offset capacity losses during the mission. To calculate the mass of the spares and the number of launches, we used the same dose limit ($1.25D_{\rm ref}$) and Falcon~9 model (11.81~t to the reference orbit) as in the baseline case.

For candidate computing constellation $d$, $K_d$ is the minimum number of operational satellites needed to handle the target request rate, and $G_d$ is the number deployed at the start of the mission, including $G_d-K_d$ spares. The model assumed no repairs or replacements during the evaluation period. The number of operational satellites therefore reaches its minimum at the end of the year. If at least $K_d$ satellites remain operational then, the count has stayed at or above $K_d$ throughout the year. We chose $G_d$ so that the probability of retaining at least $K_d$ operational satellites after one year met or exceeded the reliability target of 95\% or 99\%.

The count criterion addresses computing capacity alone. The fraction of demand served and the mean end-to-end latency also depend on which satellites fail, when they fail, and which optical intersatellite links the surviving satellites can establish. For each failure scenario, we therefore reconfigured the optical links and checked whether the constellation could both serve at least 50\% of annual demand in every region and keep the mean end-to-end latency of admitted requests at or below 5~s.

\begin{table}[!htbp]
\centering
\footnotesize
\setlength{\tabcolsep}{2pt}
\renewcommand{\arraystretch}{1.15}
\caption{Spares for SEE-induced losses and deployment cost index  for designs sized to serve all demand.}
\label{tab:see-full-supply}
\begin{tabular*}{\columnwidth}{@{\extracolsep{\fill}}lrrrrrr@{}}
\toprule
\shortstack[l]{Loss\\scenario} & \shortstack{Reliability\\target (\%)} & \shortstack{Annual loss\\probability (\%)} &
\shortstack{Altitude\\(km)} & Spares & Launches & \shortstack{Cost\\index} \\
\midrule
Low & 95 & 0.706 & 870 & 33 & 217 & 0.6056 \\
Low & 99 & 0.706 & 870 & 36 & 218 & 0.6063 \\
Moderate & 95 & 1.044 & 510 & 46 & 218 & 0.6120 \\
Moderate & 99 & 1.044 & 510 & 51 & 218 & 0.6128 \\
High & 95 & 2.089 & 510 & 87 & 221 & 0.6192 \\
High & 99 & 2.089 & 510 & 93 & 221 & 0.6201 \\
\bottomrule
\end{tabular*}
\end{table}

Table~\ref{tab:see-full-supply} compares initial deployments that require 3,400 operational computing satellites to serve all demand. For each altitude, we calculated the number of spares, combined the initial deployment with a verified ground access plan, and checked optical network availability and compliance with the service requirements before comparing deployment cost indices. In the low-loss scenario, the selected configurations included 33 spares at 870~km for the 95\% reliability target and 36 at the same altitude for the 99\% target. In the moderate- and high-loss scenarios, the model selected 510~km for both targets. The high-loss scenario required 87 and 93 spares, respectively.

Four values of the fraction of demand served before failures, three loss scenarios, and two reliability targets yielded 24 configurations. For each configuration, we evaluated 5,000 one-year failure histories. After each failure, the model reassigned requests at one-minute intervals based on the number of surviving satellites. For each failure location, we checked whether adjacent surviving computing satellites could reconnect to one another and reestablish optical links to the relay layer. The latency for each history was calculated along the reconfigured optical paths. A history counted as a service success if the constellation served at least 50\% of annual demand in every region and the mean end-to-end latency of admitted requests did not exceed 5~s. These thresholds applied even to designs initially sized to serve all demand.

Figure~\ref{fig:see-joint-results}(a) compares service success rates in the low- and high-loss scenarios for designs that served 50\% of demand before failures. The points show the estimated success rates, and the vertical bars give two-sided 95\% Clopper--Pearson confidence intervals~\cite{clopper1934confidence}. Raising the reliability target from 95\% to 99\% increased the success rate from 95.92\% to 99.24\% in the low-loss scenario and from 96.12\% to 99.04\% in the high-loss scenario. At each reliability target, the confidence intervals for the two scenarios overlapped. Across all three scenarios, including the moderate-loss scenario, success rates ranged from 95.58\% to 96.12\% for the 95\% target and from 99.04\% to 99.24\% for the 99\% target. At each of the three higher service levels in Fig.~\ref{fig:see-joint-results}(b), every design met both requirements in all 5,000 histories. A single point and interval represent each service level because all designs had the same success rate and confidence interval (99.926--100\%).

\subsection{Comparison with an integrated Walker--Delta constellation}
\label{sec4-integrated-walker}

To assess the effect of separating communications and computing into two constellations, we compared the dual-layer architecture with a single Walker--Delta constellation in which every satellite provides both ground access and LLM inference. Each integrated satellite supports one ground-facing radio beam and carries four optical terminals for intersatellite links and two H100 SXM 80~GB GPUs. The satellite serving a user terminal can process a request on its own GPUs or forward it over optical intersatellite links to a GPU on another satellite.

\begin{figure}[!htbp]
\centering
\sbox{\ReliabilityFigure}{%
  \includegraphics[width=\PaperFigureWidth]{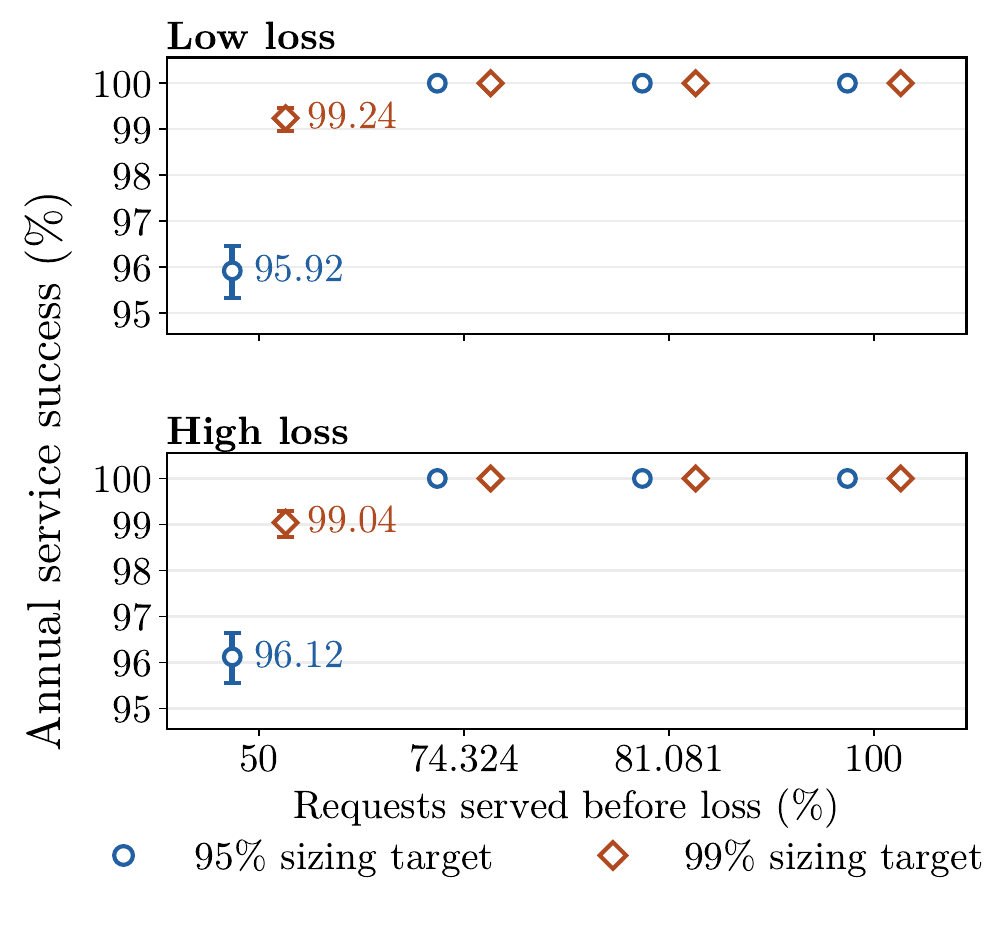}%
}
\begin{minipage}[t]{\PaperFigureWidth}
\vspace{0pt}
\centering
\usebox{\ReliabilityFigure}
\caption{Annual service success rate considering satellite losses.}
\label{fig:see-joint-results}
\end{minipage}\hfill
\begin{minipage}[t]{\PaperFigureWidth}
\vspace{0pt}
\centering
\vbox to \ht\ReliabilityFigure{%
  \vfil
  \hbox{\includegraphics[width=\linewidth]{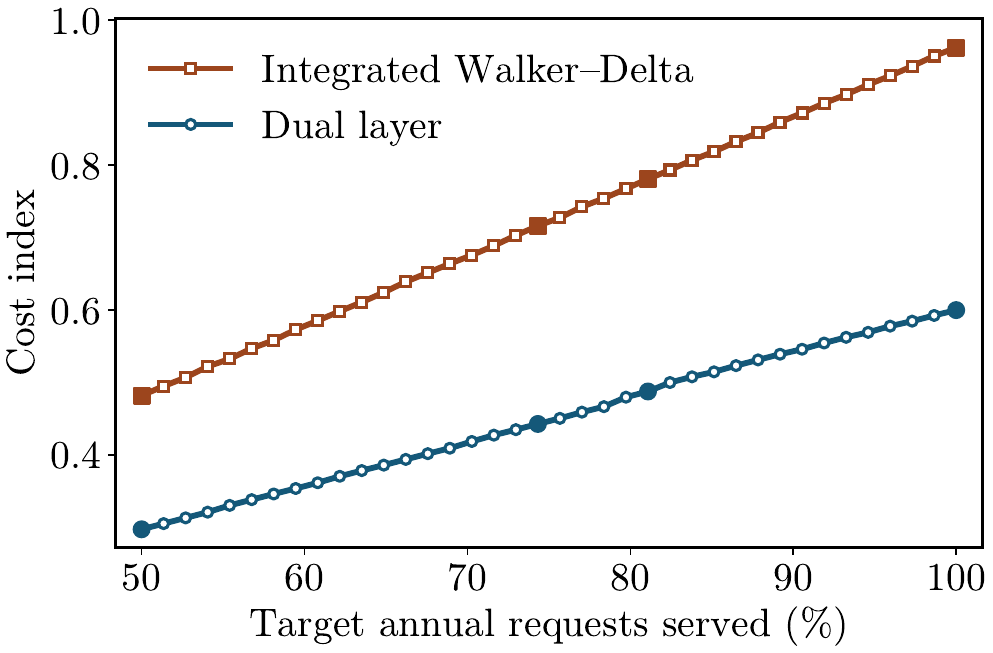}}%
  \vfil
}
\caption{Deployment cost index  by architecture and served demand levels.}
\label{fig:integrated-walker}
\end{minipage}
\end{figure}

The workload for both architectures consisted of BF16 inference with Llama~3.2~3B Instruct at an offered load of 3,000~requests/s, with 512 input tokens and 256 output tokens per request. We evaluated both architectures at the same 74 sites at one-minute intervals over 365 days. Each design had to serve at least 50\% of annual demand in every region and keep the mean end-to-end latency of admitted requests at or below 5~s. Table~\ref{tab:integrated-walker} and Fig.~\ref{fig:integrated-walker} compare deployment cost indices in the absence of permanent failures. The same dose limit of $1.25D_{\rm ref}$ applied to all satellites carrying GPUs in both architectures. To estimate shielding mass for the integrated satellites, we approximated their radiation dose using the DDSSO dose table at the same altitude. The launch model in Section~\ref{sec2-mass-cost} used the altitude and inclination of each orbit to calculate launch counts with $B_{\rm ref}=11.81$~t.

\begin{table}[!htbp]
\centering
\footnotesize
\setlength{\tabcolsep}{1.5pt}
\renewcommand{\arraystretch}{1.15}
\caption{Deployment cost indices for the integrated and dual-layer architectures.}
\label{tab:integrated-walker}
\begin{tabular*}{\columnwidth}{@{\extracolsep{\fill}}rrrrrr@{}}
\toprule
& \multicolumn{2}{c}{Integrated}
& \multicolumn{2}{c}{Dual-layer}
& \\
\cmidrule(lr){2-3}\cmidrule(lr){4-5}
\shortstack{Demand\\served (\%)} & Satellites & \shortstack{Cost\\index}
& \shortstack{Satellites\\(relay / computing)} & \shortstack{Cost\\index}
& \shortstack{Index reduction\\(\% / absolute)} \\
\midrule
50.000 & 1,701 & 0.482 & 55 / 1,700 & 0.297 & 38.30 / 0.19 \\
74.324 & 2,535 & 0.716 & 77 / 2,528 & 0.443 & 38.18 / 0.27 \\
81.081 & 2,760 & 0.781 & 81 / 2,757 & 0.488 & 37.56 / 0.29 \\
100.000 & 3,401 & 0.962 & 135 / 3,400 & 0.600 & 37.65 / 0.36 \\
\bottomrule
\end{tabular*}
\end{table}

Figure~\ref{fig:integrated-walker} plots all 38 targets for the fraction of demand served. Larger markers identify the four targets in Table~\ref{tab:integrated-walker}. At these four targets, the deployment cost index  was 37.56--38.30\% lower for the dual-layer architecture than for the integrated architecture.

To serve all demand, the integrated constellation used 19 orbital planes at an altitude of 750~km and an inclination of $90^\circ$, with 179 satellites per plane and a Walker phasing parameter of 18. The two designs required nearly the same number of GPUs (6,802 for the integrated architecture and 6,800 for the dual-layer architecture). However, 3,401 satellites provided ground access in the integrated architecture, compared with 135 in the dual-layer architecture. The term proportional to the number of satellites equipped for ground access accounted for approximately 84\% of the 0.3623 difference in the deployment cost index . The integrated architecture had 14.1\% more total allocated mass and required 266 launches, 51 more than the dual-layer architecture.

To obtain a lower bound on the deployment cost index  for the integrated architecture serving all demand, we relaxed the orbital visibility and routing constraints while retaining the minimum GPU count and the assumptions for calculating mass and launch counts. The resulting lower bound was 0.960711. The dual-layer architecture served all demand with an index of 0.599952, below the lower bound for the integrated architecture.

At full demand, an average of 13.09 satellites per site in the integrated architecture and 2.03 in the dual-layer architecture met the minimum elevation angle of $40^\circ$. The minimum number of visible satellites per site was 6 for the integrated architecture and 1 for the dual-layer architecture. end-to-end transmission of the input and response took 0.317~s and 0.471~s, respectively. Adding the mean GPU sojourn time of 4.25~s yielded mean end-to-end latencies of 4.567~s and 4.721~s. The maximum eclipse durations used to size the batteries were 35.20~min for the integrated architecture and 15.57~min for the dual-layer architecture. Even at the end of their service life, the batteries could supply the design power for 35.92~min and 15.67~min, respectively. Both architectures could therefore sustain inference throughout eclipses in the baseline case.

To isolate the contribution of the batteries, we also evaluated a case in which each satellite maintained communications but suspended GPU inference during eclipses. With $N_{\mathrm{sun},t}$ computing satellites in sunlight during one-minute interval $t$, the available computing capacity was $n_{{\rm GPU},D}N_{\mathrm{sun},t}\rho_{\max}/S$. We allocated this capacity to regions in rotation. The sunlit satellites could process 2,261--2,381~requests/s in the integrated architecture and 2,543--3,000~requests/s in the dual-layer architecture. The two designs served 76.89\% and 97.61\% of total annual demand, respectively. The dual-layer architecture served all demand in 427,658 of the 525,600 one-minute intervals. Both architectures met the 50\% minimum in every region. The 870~km DDSSO experiences eclipses during part of the year. In those intervals, battery power allowed the computing layer to continue serving all requests.

\subsection{Effect of demand growth on constellation size}\label{sec4-demand-scaling}

We increased the total request rate in steps to determine how many satellites the constellation needed to serve all demand. At each step, demand was distributed equally among the 74 representative ground sites. Table~\ref{tab:annual-bounds} limits the baseline design to 4,000 computing satellites. Here we examine the geometric limit imposed by the orbital altitude and the minimum straight-line separation $d_{\min,D}$ between adjacent computing satellites. For $N_D$ satellites equally spaced along a single circular DDSSO of radius $R_E+h_d$, the straight-line distance between neighbors is $2(R_E+h_d)\sin(\pi/N_D)$. Requiring this distance to be at least $d_{\min,D}$ gives the upper bound
\begin{equation}
N_{D,\max}(h_d)=
\frac{\pi}{\arcsin\!\left(d_{\min,D}/[2(R_E+h_d)]\right)}.
\label{eq:ddsso-demand-count-limit}
\end{equation}
Rounding the bound in Eq.~\eqref{eq:ddsso-demand-count-limit} down to the nearest integer gives the maximum number of computing satellites. Assuming that the satellites maintained equal angular spacing, we varied the minimum separation as a design input, using $d_{\min,D}=10$~km as the reference value for this analysis.

\begin{table}[!htbp]
\centering
\footnotesize
\setlength{\tabcolsep}{2pt}
\renewcommand{\arraystretch}{1.15}
\caption{Deployments serving all demand at different total request rates ($d_{\min,D}=10$~km).}
\label{tab:ddsso-demand-scaling}
\begin{tabular*}{\columnwidth}{@{\extracolsep{\fill}}rrrrr@{}}
\toprule
\shortstack{Total request rate\\(requests/s)} & \shortstack{Computing\\satellites required} & \shortstack{Computing layer\\altitude (km)} & \shortstack{Mean end-to-end\\latency (s)} & \shortstack{Cost\\index} \\
\midrule
3,000 & 3,400 & 870   & 4.721 & 0.600 \\
3,500 & 3,967 & 870   & 4.740 & 0.696 \\
4,000 & 4,534 & 870   & 4.758 & 0.792 \\
4,250 & 4,817 & 1,320 & 4.778 & 1.005 \\
4,267 & 4,836 & 1,320 & 4.778 & 1.008 \\
4,300 & 4,874 & \multicolumn{3}{c@{}}{Infeasible} \\
\bottomrule
\end{tabular*}
\end{table}

As Table~\ref{tab:ddsso-demand-scaling} shows, the model selected 870~km for request rates up to 4,000~requests/s. At this altitude, a minimum separation of 10~km allows at most 4,554 computing satellites. To accommodate the 4,817 satellites needed for 4,250~requests/s, the model selected 1,320~km, the highest altitude that met the shielding and launch payload constraints. The orbit at 1,320~km accommodates up to 4,836 satellites, equivalent to approximately 4,267.06~requests/s. Placing the 4,874 satellites needed for 4,300~requests/s in the same orbit would reduce the separation to approximately 9.92~km, below the 10~km minimum. With a minimum separation of 5~km, 5,667 computing satellites at 870~km served all demand at 5,000~requests/s. For the case of 15~km minimum, the number of satellites required for 3,000~requests/s exceeded the capacity of a single orbital plane.

In the dual-layer architecture, only the relay satellites carry ground access equipment. As demand grows, the separation requirement limits the computing capacity of the single DDSSO plane. Distributing computing satellites across several planes, as in the integrated Walker--Delta constellation in Section~\ref{sec4-integrated-walker}, relaxes this constraint. However, every satellite carrying GPUs in that design also requires ground access equipment. Most of these satellites experience eclipses, which reduce available computing capacity if inference stops during eclipse. At 3,000~requests/s, the integrated and dual-layer architectures served all demand with deployment cost indices of 0.962 and 0.600, respectively. The choice of architecture thus depends on the capacity of a single computing plane and the cost required to deploy both communications and computing equipment across multiple planes.

\FloatBarrier

\section{Conclusions}\label{sec5}

A multiobjective mixed-integer linear program was developed to design an orbital data center for LLM inference. The model jointly selects the orbital geometry and size of a Walker--Delta relay constellation and a computing constellation in a single DDSSO plane. It assigns ground links, routes requests and responses, and distributes the workload across GPUs. These decisions determine how much of the available computing capacity ground users can access while the system meets the regional service requirements and the limit on mean end-to-end latency.

The arrangement of the relay satellites affected the number of launches even when ground access and computing capacity remained the same. In the one-year simulation, a design with 135 relays in 15 planes served every request at every sampling instant and required 215 launches in total. A second design served the same demand with two fewer relays, but distributing them across 19 planes raised the launch count to 219. At full demand, the 15-plane relay constellation and its computing layer together required 51 fewer launches than the integrated Walker--Delta constellation. Under the baseline weights, the dual-layer architecture reduced the deployment cost index by 37.65\%. Restricting ground access equipment to the relay satellites accounted for most of this reduction. Shielding was sized to limit the cumulative radiation dose on each computing satellite. The failure simulations assessed how well spare satellites compensated for permanent losses. Configurations that initially served a larger fraction of demand had more capacity in reserve. That margin helped them maintain the minimum level of service in every region.

Future work will examine how demand varies by region and time of day, how a mix of input and output lengths affects service, and how to design constellations for regional coverage. The analysis will also assess how computing constellations with DDSSO planes at different altitudes perform as the number of ground sites and the total request rate increase. To evaluate a wider range of scenarios, we will adopt a more computationally efficient constellation design method~\cite{jo2026semi}.

\section*{Acknowledgments}
This work was supported by a National Research Foundation of Korea (NRF) grant funded by the Korean government (MSIT) (RS-2025-24683783) and a Korea Aerospace Administration (KASA) grant funded by the Korean government (RS-2026-25522528).

\FloatBarrier
\bibliographystyle{elsarticle-num}
\bibliography{odc_references-final}

\end{document}